\documentclass[11pt,reqno,a4paper]{amsart}

\usepackage[margin=25mm]{geometry}
\usepackage{amsmath,amssymb,amsthm,mathtools,array}
\usepackage{lmodern,microtype}
\usepackage{booktabs}
\usepackage{tikz,tikz-cd}
\usetikzlibrary{arrows.meta}
\usepackage[T1]{fontenc}
\usepackage{etoolbox}
\usepackage[hidelinks]{hyperref}

\hypersetup{
  pdftitle={Ambient metrics with prescribed holonomy},
  pdfauthor={Matthias Hammerl},
  pdfkeywords={Fefferman--Graham ambient metrics, Ricci-flat metrics, conformal holonomy, holonomy reductions},
  pdfsubject={MSC 2020. Primary 53C18; Secondary 53C29, 53C25},
  bookmarksnumbered=true,
  bookmarksdepth=2
}

\allowdisplaybreaks[2]

\AfterEndEnvironment{abstract}{\begingroup\footnotesize\fontencoding{OT1}\selectfont\endgroup}

\newtheorem{thm}{Theorem}[section]
\newtheorem{mainthm}{Theorem}
\newenvironment{mainresult}[2]{%
  \renewcommand{\themainthm}{#1}%
  \begin{mainthm}[#2]%
}{\end{mainthm}}
\newtheorem*{introinfinitesimal}{Theorem~\ref{infequalityA}}
\newtheorem*{introchoice}{Theorem~\ref{main}}
\newtheorem*{introparameters}{Theorem~\ref{formalmain}}
\newtheorem*{introdefinite}{Corollary~\ref{definite}}
\newtheorem{lem}[thm]{Lemma}
\newtheorem{prop}[thm]{Proposition}
\newtheorem{cor}[thm]{Corollary}
\theoremstyle{remark}
\newtheorem{rema}{Remark}[section]

\newcommand{\g}{\mathfrak g}
\newcommand{\h}{\mathfrak h}
\newcommand{\hprescribed}{{\overline{\mathfrak h}}}
\newcommand{\Hprescribed}{{\overline{\mathcal H}}}
\newcommand{\D}{\mathcal D}
\newcommand{\T}{\mathcal T}
\newcommand{\R}{\mathcal R}
\newcommand{\Ric}{\operatorname{Ric}}
\newcommand{\Div}{\operatorname{div}}
\newcommand{\rk}{\operatorname{rk}}
\newcommand{\im}{\operatorname{im}}
\newcommand{\tr}{\operatorname{tr}}
\newcommand{\so}{\mathfrak{so}}
\newcommand{\slie}{\mathfrak{sl}}
\newcommand{\gl}{\mathfrak{gl}}
\newcommand{\spn}{\operatorname{span}}
\newcommand{\C}{\mathbb C}
\newcommand{\pair}[2]{\langle #1,#2\rangle}

\makeatletter
\patchcmd{\@maketitle}{\global\topskip42\p@}{\global\topskip6\p@}{}{}
\patchcmd{\@setauthors}{\@topsep30\p@}{\@topsep17\p@}{}{}
\makeatother

\title{Ambient metrics with prescribed holonomy}
\author{Matthias Hammerl}
\email{matthias.hammerl@univie.ac.at}

\date{21 December 2026}

\begin{document}
\raggedbottom
\begin{abstract}
\hyphenpenalty=10000
We show that every smooth obstruction-flat conformal structure of even dimension $n\ge4$ admits, locally on a dense open set, an ambient metric for which infinitesimal conformal and ambient holonomy agree and all parallel tractors extend simultaneously to infinite order. For real-analytic data we obtain, in a neighbourhood of each regular point, a Ricci-flat ambient metric with the same holonomy algebra as the conformal structure. We give a purely algebraic criterion for the local realisation of prescribed ambient holonomy and parametrise the ambiguity compatible with a given holonomy reduction. In definite signature, at most one real-analytic Ricci-flat ambient metric in fixed normal form has proper holonomy. For a single non-flat conformal structure of signature $(3,3)$ we realise the holonomy algebras \mbox{$\mathfrak{sp}(1,1)\subsetneq\mathfrak{su}(2,2)\subsetneq\mathfrak{spin}(4,3)\subsetneq\so(4,4)$} by ambient metrics agreeing to any prescribed finite order at a common point of the cone.
\end{abstract}
\maketitle
\vspace{-2.05\baselineskip}
\section{Introduction}
\begingroup
\linespread{0.96}\selectfont
\hyphenpenalty=10000
Fefferman and Graham \cite{FG85,FG12} introduced the ambient metric as a means of studying conformal geometry in dimension~$n$ through Ricci-flat geometry in dimension~$n+2$.

Can this passage be made without enlarging holonomy?

One would like to lift almost Einstein scales to parallel vector fields on the ambient space and twistor spinors to parallel spinors. Both correspond naturally to parallel conformal tractors (see~\cite{BEG94}). A further example is the parallel orthogonal complex structure on the tractor bundle of a CR~Fefferman~space~\cite{CG08}.

Parallel tractors are represented by fields parallel along the metric cone~\cite{CG03}. By the holonomy principle, equality of conformal and ambient holonomy would ensure that all these fields extend locally and simultaneously to parallel fields on the ambient space.

In odd dimensions the answer is affirmative in the following sense. For smooth data Graham and Willse \cite{GW12} proved that every parallel tractor tensor extends to a field parallel to infinite order along the cone. Another way to see this is via the equality of infinitesimal conformal and ambient holonomy \cite{CGGH16}. For real-analytic data the restricted holonomy groups thus agree.

In even dimension $n\ge4$ Graham and Willse \cite{GW12} obtained parallel extensions to order $n/2-1$, the order to which the ambient metric is determined. The infinitesimal holonomy algebras still agree if one allows at most $n/2-2$ transverse arguments in the ambient curvature and its covariant derivatives \cite{CGGH16}.

If the Fefferman--Graham obstruction tensor vanishes, ambient metrics Ricci-flat to infinite order exist also in even dimensions, with an ambiguity at order $n/2$ \cite{FG12}. Graham and Willse \cite{GW12} gave examples in which a parallel tractor admits a parallel extension to infinite order for exactly one choice of the ambiguity, for infinitely many or for none.

For a given obstruction-flat conformal structure of even dimension we determine which ambient holonomy algebras can occur locally and describe the freedom in the choice of the ambient metric.

Let $\T$ be the standard tractor bundle of a conformal manifold $(M,c)$, $\mathcal G\to M$ its metric cone and $\widetilde{\mathcal G}$ the ambient space. For $z\in\mathcal G_x$ denote the infinitesimal conformal and ambient holonomy algebras by $\mathfrak{hol}_x$ and $\widetilde{\mathfrak{hol}}_z$. In defining $\widetilde{\mathfrak{hol}}_z$ we allow any number of transverse arguments. Under the natural identification $\T_x\simeq T_z\widetilde{\mathcal G}$ we have $\mathfrak{hol}_x\subseteq\widetilde{\mathfrak{hol}}_z$ for every ambient metric.

\endgroup
\newcommand{\infholstatement}[1]{%
Let $(M,c)$ be smooth and obstruction-flat of even dimension $n\ge4$. Each point of a dense open subset of $M$ has a neighbourhood $U$ over which there is a smooth ambient metric, Ricci-flat to infinite order along the cone, such that
\[
 #1=\widetilde{\mathfrak{hol}}_z
 \qquad\text{for all }x\in U\text{ and }z\in\mathcal G_x.
\]}
\begin{samepage}
\begin{introinfinitesimal}[Equality of infinitesimal holonomies]
\infholstatement{\mathfrak{hol}_x}
\end{introinfinitesimal}
\end{samepage}

In the real-analytic case we may take this dense open set to be the \emph{regular locus}, where the canonical isotropic tractor line is in general position relative to the local conformal holonomy algebra. In the smooth case we require in addition that $\dim\mathfrak{hol}_x$ be locally constant.

To make this precise, let $\mathcal H_x$ denote the tractor holonomy algebra at $x$ on a fixed connected neighbourhood. Parallel transport identifies these algebras at different points while the canonical isotropic line varies. This line determines a natural inclusion $T_x^*M\hookrightarrow\so(\T_x)$. The rank of the conformal holonomy distribution of Leistner and Lischewski \cite{LL17} is
\[
 \dim(\mathcal H_x\cap T_x^*M).
\]
For this fixed reduction the regular locus is the open dense set where the rank is minimal (Section~\ref{sec:holonomyA}). If the minimum is positive, the regular locus consists precisely of the open curved orbits in the sense of \cite{CGH14} (see \cite{H26B}). To test regularity at a given point we take the neighbourhood small enough to realise its local holonomy algebra.

In particular, on the dense open set of Theorem~\ref{infequalityA} all parallel tractors extend locally and simultaneously to fields parallel to infinite order along the cone. For real-analytic data we can choose a real-analytic Ricci-flat ambient metric whose holonomy algebra agrees with the local conformal holonomy algebra. All parallel tractors then extend to parallel fields in a neighbourhood of the cone.

For equality of infinitesimal holonomies in the smooth case, the additional assumption that $\dim\mathfrak{hol}_x$ be locally constant cannot in general be dispensed with. In signature $(2,2)$ we exhibit a regular point at which infinitesimal ambient holonomy strictly contains infinitesimal conformal holonomy for every ambient metric Ricci-flat to infinite order along the cone (Proposition~\ref{PWinfA}).

We now consider real-analytic data. Requiring equality of conformal and ambient holonomy may determine the Fefferman--Graham ambiguity uniquely or leave an infinite-dimensional family of choices. The remaining freedom is governed by the rank of the conformal holonomy distribution (\hyperlink{intro:parameters}{Theorem~\ref*{formalmain}} below).

At the other extreme, one can always choose an ambient metric of full orthogonal holonomy.

Which intermediate holonomy algebras can be realised by varying the ambiguity?

\begin{introchoice}[Realisation of ambient holonomy, real-analytic case]
Let $(M,c)$ be real-analytic and obstruction-flat of even dimension $n\ge4$, and let $\h\subseteq\so(V)$ be its local conformal holonomy algebra in a tractor fibre $V$. For each Lie subalgebra $\h\subseteq\mathfrak k\subseteq\so(V)\simeq\Lambda^2V$ put
\[
 r(\mathfrak k)=\min_{\ell}\dim\bigl(\mathfrak k\cap(\ell\wedge\ell^\perp)\bigr),
\]
where $\ell$ ranges over the isotropic lines in $V$. A point $x$ is \hyperref[sec:holonomyA]{$\mathfrak k$-regular} if its canonical tractor line attains this minimum after parallel transport to $V$. A Lie subalgebra $\h\subseteq\hprescribed\subseteq\so(V)$ occurs locally as the holonomy algebra of a real-analytic Ricci-flat ambient metric if and only if
\[
 r(\mathfrak k)<r(\hprescribed)\qquad\text{for every Lie algebra }\h\subseteq\mathfrak k\subsetneq\hprescribed.
\]
In this case $\hprescribed$ can be realised at every $\hprescribed$-regular point $x$. Fix $z\in\mathcal G_x$ and a real-analytic Ricci-flat ambient metric $\widetilde g_0$ in normal form. There exist realisations of $\hprescribed$ agreeing with $\widetilde g_0$ to arbitrarily high finite order at $z$ if and only if $\hprescribed$ contains the holonomy algebra of $\widetilde g_0$.
\end{introchoice}

Thus the conformal holonomy representation alone determines which ambient holonomy algebras can occur locally. Any finite collection of these algebras can be realised by metrics agreeing to any prescribed finite order at a common point of the cone. Indeed, choose a point regular for all these algebras and for $\h$ and take the jet of a metric realising $\h$. Full orthogonal holonomy can be realised in this way at every point.

The same integer $r(\hprescribed)$ determines the freedom in the choice of ambient metric. If we require only that the holonomy algebra be contained in $\hprescribed$, the rank inequality in Theorem~\ref{main} is unnecessary.

\begin{introparameters}[Parametrisation, real-analytic case]\hypertarget{intro:parameters}{}
Let $(M,c)$ be real-analytic and obstruction-flat of even dimension $n\ge4$ and fix a real-analytic scale. For a Lie subalgebra $\h\subseteq\hprescribed\subsetneq\so(V)$ put $r=r(\hprescribed)$. Locally on the $\hprescribed$-regular locus the real-analytic Ricci-flat ambient metrics in normal form whose holonomy algebra is contained in $\hprescribed$ are parametrised by
\[
 \begin{aligned}
 \tfrac12 r(r-1)&\quad\text{arbitrary analytic functions of $n$ variables and}\\
 r&\quad\text{arbitrary analytic functions of $n-1$ variables.}
 \end{aligned}
\]
There is exactly one such ambient metric if and only if $r=0$.
\end{introparameters}

\linespread{0.92}\selectfont
\begin{samepage}
When $r>0$ the parametrisation involves a choice of transverse hypersurface and splitting. The analytic statement follows from the formal one by convergence (Proposition~\ref{preserve}).\par\nopagebreak[4]

For smooth data the rank criterion of Theorem~\ref{main} holds for formal ambient holonomy and Theorem~\ref{formalmain} parametrises the formal ambient metrics by smooth functions. At each point of the cone we can even realise full orthogonal infinitesimal holonomy while retaining any finite jet there of a given formal Ricci-flat ambient metric (Theorem~\ref{infrealisationA}).
\par
\end{samepage}

The key observation is that the enlargement of formal holonomy is entirely accounted for by a single transverse curvature coefficient along the cone. This follows from the Yang--Mills equation for the ambient Levi-Civita connection. Using the algebraic curvature completion theorem of~\cite{H26B}, we reduce the extension of a given proper holonomy reduction to a divergence equation for a symmetric tensor on a distribution of rank~$r$.

\begin{samepage}
For real-analytic obstruction-flat conformal structures we obtain the following examples (Sections~\ref{sec:rigidity} and~\ref{sec:geometricapplications}).

\begin{center}
\small
\begin{tabular*}{\linewidth}{@{\extracolsep{\fill}}lcl@{}}
\toprule
Geometry & $r$ & Local parameters \\
\midrule
Definite signature, proper holonomy & $0$ & Unique normal form \\
CR Fefferman spaces & $1$ & One function on the CR manifold \\
Pure radiation with parallel rays & $1$ & One function on the local space of rays \\
Bryant distributions & $3$ & Three functions of six variables and three of five variables \\
\bottomrule
\end{tabular*}
\end{center}
\end{samepage}

On CR Fefferman spaces we recover the classical family of Ricci-flat K\"ahler ambient metrics \cite{Fef76,Gra87}. Each extends the parallel tractor complex structure \cite{GW12}. All have full special unitary holonomy with at most one exception. For Bryant distributions we obtain Ricci-flat ambient metrics of full holonomy $\operatorname{Spin}(4,3)$, as envisaged by Graham and Willse~\cite{GW12}.

We show that if $r(\h)=0$, the obstruction tensor vanishes and equality of conformal and ambient holonomy determines a canonical ambient metric on the regular locus. If $\h$ contains no non-zero rank-two nilpotent endomorphism, this metric exists locally at every point, formally for smooth data and analytically for analytic data. For analytic data a parallel orthogonal tractor hypercomplex structure thus determines a unique hyperk\"ahler ambient metric extending it. Our construction recovers and extends the uniqueness results of \cite{GW12} for determining tractors.

\newcommand{\definiteholonomystatement}{%
Let $(M,c)$ be a real-analytic conformal manifold of definite signature and even dimension $n\ge4$ with proper conformal holonomy algebra~$\h$. Then the obstruction tensor vanishes. Fix an analytic scale. Locally on the regular locus there is a unique real-analytic Ricci-flat ambient metric in normal form with holonomy algebra~$\h$. Every other real-analytic Ricci-flat ambient metric in this normal form has full orthogonal holonomy.

At any given point of the cone over this locus, ambient metrics of full orthogonal holonomy can be chosen to agree with the canonical metric to any prescribed finite order.}
\begin{introdefinite}[Ambient holonomy in definite signature]
\definiteholonomystatement
\end{introdefinite}

The canonical ambient metric in Corollary~\ref{definite} need not extend beyond the regular locus. In every even dimension $n\ge4$ we construct real-analytic examples for which its critical coefficient has a non-removable simple pole along the zero set of an almost Einstein scale. At such a zero every analytic Ricci-flat ambient metric has full orthogonal holonomy (Appendix~\ref{app:almostEinstein}).

In indefinite signature several intermediate holonomy algebras can occur. We show that every formal or analytic ambient holonomy algebra satisfies the conformal Berger criterion of~\cite{H26B}. This allows us to classify all ambient holonomy enlargements in Lorentzian signature and all strict enlargements acting completely reducibly in arbitrary signature (Appendix~\ref{sec:classificationconsequences}).

We construct a non-flat real-analytic conformal structure of signature $(3,3)$ with a three-dimensional space $W$ of parallel spin tractors. For each subspace $S\subseteq W$ Proposition~\ref{fourholA} gives a real-analytic Ricci-flat ambient metric for which precisely the spin tractors in $S$ extend to parallel ambient spinors. Its holonomy algebra is the pointwise stabiliser of $S$. A complete flag in $W$ thus gives rise to the chain of ambient holonomy algebras
\[
 \mathfrak{sp}(1,1)\subsetneq\mathfrak{su}(2,2)\subsetneq\mathfrak{spin}(4,3)\subsetneq\so(4,4).
\]
The metrics may be chosen to agree to any prescribed finite order at a common point of the cone.

\subsection*{AI use}
The author used ChatGPT in working out technical details, constructing examples and counterexamples, testing conjectures, developing and checking proofs and working out classifications. The underlying mathematical ideas, as well as any remaining mathematical misconceptions, are his own. The author takes full responsibility for the mathematical content of the article.

\linespread{0.985}\normalsize
\newpage
\noindent\emph{Organisation of the paper.}\hfill{\small\emph{Page}}\par\nobreak
\smallskip
\begingroup
\small
\renewcommand{\arraystretch}{1.08}
\newcommand{\guideentry}[3]{\hyperref[#1]{#2\ref*{#1}}&\nameref{#1}&#3&\pageref{#1}}
\noindent\begin{tabular*}{\linewidth}{@{\extracolsep{\fill}}lllr@{}}
\guideentry{sec:reconstruction}{\S\,}{}\\
\guideentry{sec:extension}{\S\,}{Theorems~\ref{infequalityA} and~\ref{formalmain}}\\
\guideentry{larger}{\S\,}{\hyperref[main]{Theorem~\ref*{main}}}\\
\guideentry{sec:rigidity}{\S\,}{\hyperref[definite]{Corollary~\ref*{definite}}}\\
\guideentry{sec:geometricapplications}{\S\,}{\hyperref[fourholA]{Proposition~\ref*{fourholA}}}\\[4pt]
\guideentry{app:analysis}{App.~}{\hyperref[app:jets]{Lemma~\ref*{app:jets}}}\\
\guideentry{sec:canonicalexceptional}{App.~}{\hyperref[PWinfA]{Proposition~\ref*{PWinfA}}}\\
\guideentry{sec:classificationconsequences}{App.~}{Corollaries~\ref{completereducibleA} and~\ref{lorentzianA}}
\end{tabular*}\par
\endgroup
\smallskip

\section{Formal holonomy and critical curvature}\label{sec:reconstruction}
\subsection{Holonomy reductions, infinitesimal and formal holonomy}\label{sec:holonomyA}
Let $(M,c)$ be a conformal manifold of signature $(p,q)$ with $p$ positive and $q$ negative squares, $n=p+q\ge3$, with its normal standard tractor bundle $\T$. We follow the notation of \cite{H26B}. For tractor bundles, their filtrations and Weyl structures see \cite{CS09}. Let $V$ be the standard tractor space, $G=\mathrm{O}(V)$ and $\g=\so(V)$. Let $P$ be the stabiliser of an isotropic line. For $\ell\in Q=G/P$ denote the corresponding parabolic subalgebra and its nilradical by $\mathfrak p_\ell$ and $\mathfrak p_{\ell,+}$, respectively. We use
\[
 (u\wedge v)z=(v,z)u-(u,z)v,\qquad \pair{a}{b}=-\tr(ab)/2,
 \qquad \mathfrak p_{\ell,+}=\mathfrak p_\ell^\perp=\ell\wedge\ell^\perp.
\]
For $\h\subseteq\g$ a Lie subalgebra, put
\[
 \h_\ell^1=\h\cap\mathfrak p_{\ell,+},\qquad
 \mathfrak j(\h)=\spn_{\ell\in Q_{\rm reg}(\h)}\h_\ell^1,\qquad
 \mathcal K_0(\h)=\mathcal R_0\cap S^2\h,
\]
where $\mathcal R_0$ denotes Ricci-flat algebraic curvature operators and $Q_{\rm reg}(\h)$ is the minimum-rank locus of the family $\h_\ell^1$ (also denoted by $\h^1$). By \cite[Theorem~A]{H26B} the nilradical-generated ideal $\mathfrak j(\h)$ is spanned by the images of differences of Ricci-flat $\h$-valued algebraic curvature completions of the same data, with $\ell$ varying over any non-empty open subset of $Q_{\rm reg}(\h)$.

We denote by $\mathcal E[w]$ the line bundle of conformal densities of weight $w$. Every metric $g\in c$ trivialises $\mathcal E[w]$, and for $\widehat g=e^{2\omega}g$ the representatives of a section $\sigma$ are related by $\widehat\sigma=e^{w\omega}\sigma$. Equivalently, conformal densities of weight $w$ are homogeneous functions of degree $w$ on the metric cone $\mathcal G$. We write $E[w]=E\otimes\mathcal E[w]$ for a vector bundle $E$.

Let $\mathcal L\cong\mathcal E[-1]$ be the canonical isotropic tractor line and $\mathcal A=\so(\T)$ the adjoint tractor bundle, with filtration
\[
 \mathcal A\supset\mathcal A^0\supset\mathcal A^1,\qquad
 \mathcal A^0_x=\mathfrak p_{\mathcal L_x},\quad
 \mathcal A^1_x=\mathfrak p_{\mathcal L_x,+}.
\]
The canonical projection $\Pi:\mathcal A\to TM$ is the quotient by $\mathcal A^0$ followed by the soldering isomorphism. The invariant pairing identifies $\mathcal A^1$ with $T^*M$; we use the insertion $\iota:T^*M\to\mathcal A^1$ given by the negative of the pairing-dual of the projection, as in \cite[Section~3]{H26B}. Write $\mathcal H$ for the normal tractor holonomy algebra bundle. A parallel Lie subalgebra bundle $\Hprescribed\subseteq\mathcal A$ with $\mathcal H\subseteq\Hprescribed$ determines $\Hprescribed^1=\Hprescribed\cap\mathcal A^1$ and $\mathcal H^1=\mathcal H\cap\mathcal A^1$. The associated cotangent and tangent subspaces are
\[
 \mathcal F_{\Hprescribed}=\iota^{-1}(\Hprescribed^1)\subseteq T^*M,\qquad
 \D_{\Hprescribed}=\boldsymbol g^{-1}(\mathcal F_{\Hprescribed}\otimes\mathcal E[2])\subseteq TM,
\]
where $\boldsymbol g\in\Gamma(S^2T^*M[2])$ is the conformal metric. We call $\D_{\mathcal H}$ the holonomy distribution and $\D_{\Hprescribed}$ the distribution associated to the reduction. We use $\h,\hprescribed$ for the algebras in a comparison fibre of $\mathcal H,\Hprescribed$ and, where no confusion is possible, for their fibres.

For $\h\subseteq\mathfrak k\subseteq\g$ let $\mathfrak k_x$ be the image of $\mathfrak k$ under local parallel transport to $x$. On a simply connected patch this is independent of the path since the connected holonomy group normalises $\mathfrak k$. A point $x$ is $\mathfrak k$-regular if $\dim(\mathfrak k_x\cap T_x^*M)=r(\mathfrak k)$. Equivalently, the canonical tractor line $\mathcal L_x$, transported to $V$, attains the minimum defining $r(\mathfrak k)$.

The regular loci for $\h$ and $\hprescribed$ may differ. On each constant-rank locus the intersections form a smooth subbundle which need not be parallel. Both regular loci are dense since the canonical-line map in a radially parallel tractor frame is a local diffeomorphism at its centre \cite[Section~3]{H26B}. For a proper algebra of positive generic intersection rank the regular model locus consists precisely of the open orbits of the connected group of the algebra, and the intersections there are totally isotropic under the tangent identification \cite[Theorem~2.3]{H26B}. The normaliser preserves the intersection rank and hence has the same open-orbit locus. Applying \cite[Theorem~2.6]{CGH14} to the reduction to $N_G(\h)$ gives the assertion in the introduction. In generic rank zero the regular locus is the zero-intersection locus and need not be an open orbit.

Parallelism of $\Hprescribed$ alone means that the full tractor holonomy group is contained in the normaliser of $\hprescribed$, not necessarily that $\h\subseteq\hprescribed$. For a holonomy reduction to $\hprescribed$ we require this inclusion. For the relation to reductions given by parallel tractor tensors see \cite{CGH14}. We compare the conformal and ambient holonomy algebras in a common tractor fibre over a simply connected patch, using connected ambient neighbourhoods of its cone with the indicated local holonomy. The Lie algebra condition suffices for extension of parallel tensors annihilated by $\hprescribed$ on simply connected neighbourhoods. On shrinking a patch the prescribed parallel bundle is restricted, whereas the smooth tractor holonomy algebra may decrease.

For a connection $\nabla$ on $\mathcal V\to M$ the infinitesimal holonomy algebra at $x\in M$ is
\[
 \mathfrak{hol}_x(\nabla)=\spn_{\mathbb R}
 \big\{\nabla_{\xi_k}\cdots\nabla_{\xi_3}\big(R^\nabla(\xi_1,\xi_2)\big)(x)
 \mid k\ge2,\ \xi_i\in\mathfrak X(M)\big\},
\]
where $\nabla$ acts on $\operatorname{End}\mathcal V$ \cite[(1-2)]{CGGH16}. This algebra depends only on the infinite jet of $\nabla$ at $x$. For analytic connections it equals the Lie algebra of the holonomy group \cite[Ch.~II]{KN63}.

Let $n=2m\ge4$ and suppose that the obstruction vanishes. A formal ambient metric is a full Taylor series in straight normal form, Ricci-flat to all orders. A smooth representative has this Taylor series and is Ricci-flat to infinite order along the metric cone $\mathcal G\subset\widetilde{\mathcal G}$. For a smooth or analytic Ricci-flat ambient metric we require the Ricci tensor to vanish on a neighbourhood of the cone.

The ambient Levi-Civita connection induces the normal tractor connection along the metric cone \cite{CG03}. For $z\in\mathcal G_x$ we identify $\T_x$ with $T_z\widetilde{\mathcal G}$ by evaluation at $z$. Under this identification we write $\mathfrak a_x=\operatorname{ev}_z(\mathfrak{hol}_x)$ and $\mathfrak b_z=\widetilde{\mathfrak{hol}}_z$ for the infinitesimal holonomy algebras of the normal tractor connection and the Levi-Civita connection $\widetilde\nabla$ of a smooth representative, respectively. In defining $\mathfrak b_z$ we allow arbitrary ambient vector fields. If at most $m-2$ of the fields $\xi_1,\ldots,\xi_k$, including the two curvature arguments, are allowed to be somewhere transverse to $\mathcal G$, the resulting span equals $\mathfrak a_x$ by \cite[(1-4) and Theorem~1.1]{CGGH16}.

The formal holonomy algebra $\h_{\mathrm{for}}$ is generated by the $\mathfrak b_z$ along the cone, transported to a common fibre by the tractor connection. In the comparison fibre at $x$ we have
\[
 \mathfrak a_x\subseteq\mathfrak b_z\subseteq\h_{\mathrm{for}}
 \subseteq\operatorname{Lie}\mathrm{Hol}_z(\widetilde\nabla).
\]
The last inclusion follows from Ambrose--Singer. Only the last algebra can depend on the choice of representative of a given formal metric.

A formal ambient metric preserves the reduction to $\Hprescribed$ if $\h_{\mathrm{for}}\subseteq\hprescribed$. For an actual ambient metric we require the analogous inclusion for its holonomy algebra. These conditions are independent of normal form and scale. They imply parallel extension of $\Hprescribed$ as a Lie subalgebra bundle, which by itself gives only containment in the normaliser.

In a tractor frame obtained by parallel transport along coordinate rays and extended by transverse parallel transport, formal preservation amounts to the connection coefficients being $\hprescribed$-valued to all orders. One direction follows by differentiation and brackets; the converse follows successively from $F_{\rho i}=\partial_\rho A_i$, since the difference between ordinary and covariant derivatives at each step involves only lower curvature and connection derivatives. Parallel transport in such a frame identifies $\Hprescribed$ with the constant algebra $\hprescribed$.

Fix $g\in c$ and denote its Levi-Civita connection by $D$. The inclusion $\mathcal E[-1]\hookrightarrow\T$ defines the canonical tractor in $\Gamma(\T[1])$. Let $X$ be its representative in this scale. Along the corresponding section of the cone let $Z$ denote the inclusion of $TM$ and $Y$ the null normal with $(X,Y)=1$. Then $\D_{\Hprescribed}$ corresponds to $\hprescribed_{[X]}^1$ via $w\mapsto X\wedge Z(w)$. Set
\[
 R=(\widetilde\nabla^{m-2}\widetilde R)(Y,\ldots,Y;\,\cdot,\cdot)\in\R_0.
\]
In straight normal form write
\[
 \widetilde g=2\rho\,dt^2+2t\,dt\,d\rho+t^2g_\rho,\qquad
 g_\rho=g+\sum_{j\ge1}\rho^j g_j.
\]
We use ordinary Taylor coefficients. Normal form is obtained by null geodesics fixing the cone \cite{FG12}. In normal form $\delta_s(t,x,\rho)=(st,x,\rho)$. These dilations have infinitesimal generator $T=\left.\frac{d}{ds}\delta_s\right|_{s=1}=t\partial_t$. At $t=1,\rho=0$ we have $X=T$, $Y=\partial_\rho$ and $Z_i=Z(\partial_i)=\partial_i$ under the ambient identification \cite{CGGH16}. For the tractor connection we have
\[
 \nabla_i X=Z_i,\qquad \nabla_i Z_j=Z(D_i\partial_j)-P_{ij}X-g_{ij}Y,
\]
where $P$ is the Schouten tensor of $g$. We use the wedge convention fixed above.

\subsection{The Yang--Mills equation}
We first consider the transverse Taylor expansion of a connection independently of the Ricci equations. Parallel transport in the transverse direction identifies its fibres with those on the cone. The Yang--Mills equation then determines the successive transverse curvature coefficients from the connection along the cone, except for one coefficient in even dimension. For the corresponding expansion on conformally compact manifolds, including the obstruction current and the divergence constraint on the free data, see \cite[Theorem~1.5 and Section~7]{GLWZ23}. In the following proposition the straight homogeneous background metric, including its full Taylor series $G=g_\rho$, is fixed.

\begin{prop}[Formal holonomy of Yang--Mills connections]\label{YMdevelopment}
Let a connection with values in a finite-dimensional Lie algebra on a straight homogeneous ambient background of dimension $n+2$, $n\ge3$, satisfy the Yang--Mills equation and $\iota_TF=0$, where $T$ is the Euler field and $F$ its curvature. The connection and background may be formal. Choose a frame along the metric cone by parallel transport along coordinate rays, extended in parallel along the transverse curves and the dilation orbits. Let $\h$ be the holonomy algebra of the connection along the cone and write $A_i=\sum_{j\ge0}\rho^j A_{j,i}$ for the spatial coefficients in this frame.

In odd dimension, for the fixed ambient background, the transverse Taylor series is uniquely determined by the connection along the cone and takes values in $\h$. In even dimension $n=2m$ the only additional Taylor coefficient not determined by the recursion from the preceding ones is $A_{m-1}$. There is a resonance equation on the preceding coefficients and an additional divergence equation on the critical coefficient. For a solution, the formal holonomy is precisely the Lie algebra generated by $\h$ and the values of $A_{m-1}$ in the comparison frame. In particular, containment of these values in a prescribed algebra containing $\h$ implies containment of every subsequent coefficient and curvature jet in that algebra.
\end{prop}
\begin{proof}
Choose the transverse parallel frame at $t=1$ and extend it in parallel along the dilation orbits. Since $\iota_TF=0$, $A_t=A_\rho=0$ and $\partial_t A_i=0$.

Write $G=g_\rho$, $F$ for curvature, $v=|\det G|^{1/2}$ and $\mathsf D_i=\partial_i+[A_i,-]$. The inverse metric has components $\widetilde g^{t\rho}=t^{-1}$, $\widetilde g^{\rho\rho}=-2\rho t^{-2}$ and $\widetilde g^{ij}=t^{-2}G^{ij}$ (and the symmetric counterparts). Since $F_{\rho i}=A'_i$,
\[
 F^{ti}=t^{-3}G^{ij}A'_j,\qquad F^{\rho i}=-2\rho t^{-4}G^{ij}A'_j,\qquad
 F^{ij}=t^{-4}G^{ia}G^{jb}F_{ab}.
\]
Introduce the radial curvature density $H^i=vG^{ij}A'_j$ and the skew density $K^{ji}=vG^{ja}G^{ib}F_{ab}$. Taking the coupled divergence with density $t^{n+1}v$ gives the system
\begin{equation}\label{radialYM}
 (n-4-2\rho\partial_\rho)H^i=-\mathsf D_jK^{ji},\qquad
 A'_i=v^{-1}G_{ij}H^j,\qquad \mathsf D_iH^i=0.
\end{equation}
For fixed $G$, the first equation determines $H_s$ from $A_0,\ldots,A_s$ unless $n-4-2s=0$; the second then determines $A_{s+1}$. Equivalently, on the coefficient $A_j$ the radial indicial factor (after multiplication by the invertible initial density and inverse metric) is $j(n-2-2j)$. Its roots are $0$ and $(n-2)/2$; the zero root is the prescribed connection on the cone. In even dimension the only non-negative integral resonance is $s=m-2$, corresponding to $A_k$, $k=m-1$. Here the first equation imposes a condition on the preceding coefficients rather than determining $H_{m-2}$. The remaining divergence equation constrains this free coefficient. In odd dimension there is no resonance.

The connection along the cone $A_0$ is $\h$-valued. The recursion uses only spatial differentiation, brackets and scalar coefficients. Thus in even dimension $A_j$ is $\h$-valued for $j<k$, and all subsequent coefficients lie in the algebra generated by $\h$ and the values of $A_k$. In odd dimension all coefficients lie in $\h$. Conversely the coefficient values belong to the algebra generated by the transported curvature jets, by the radial curvature identity (cf.\ \cite{Mic08}).

It remains to consider the last equation in \eqref{radialYM}. Put $C=\mathsf D_iH^i$ for a formal solution of the first two equations. Then
\[
 (n-4-2\rho\partial_\rho)C=0.
\]
Indeed $[A'_i,H^i]=0$ by symmetry of $G^{ij}$ and $\mathsf D_i\mathsf D_jK^{ji}=\tfrac12[F_{ij},K^{ji}]=0$ by the symmetries of the contraction. Thus $C=0$ in odd dimension and $C=\rho^{m-2}C_{m-2}$ in even dimension. In even dimension, modulo a parallel algebra bundle $\Hprescribed$ with $\hprescribed\supseteq\h$, the coefficient $C_{m-2}$ is $kv(0)\Div^\nabla[A_k]$, $k=m-1$, since the lower coefficients are $\h$-valued. Here $\Div^\nabla$ is the coupled divergence for the connection along the cone and the initial metric. For a Yang--Mills connection this coefficient vanishes.
\end{proof}
The critical coefficient is subject to the resonance and divergence equations in \eqref{radialYM}. In the Levi-Civita case we must also solve the Ricci equations.

\subsection{The critical curvature of a Ricci-flat ambient metric}\label{sec:criticalA}
Straightness gives $\widetilde\nabla T=\mathrm{id}$, hence $\widetilde R(U,V)T=0$ and $\iota_T\widetilde R=0$ by pair symmetry. By the contracted second Bianchi identity Ricci-flatness implies the Yang--Mills equation, so Proposition~\ref{YMdevelopment} applies. The connection along the metric ray bundle induces the normal tractor connection.

\begin{thm}[Critical curvature reconstruction]\label{reconstruct}
Let $n=2m\ge4$ and let a formal Ricci-flat ambient normal form be given on a connected comparison patch $M$. For every parallel Lie subalgebra bundle $\Hprescribed\supseteq\mathcal H$, the formal metric preserves the reduction if and only if $\im R_x\subseteq\Hprescribed_x$ along the scale section. Thus the formal holonomy algebra is given by
\[
 \h_{\mathrm{for}}=\operatorname{Lie}\langle\h,\tau_x(\im R_x):x\in M\rangle,
\]
where $\tau_x$ is tractor parallel transport to the comparison fibre. For a given analytic Ricci-flat metric on a connected ambient neighbourhood of the cone this is its holonomy algebra and its infinitesimal holonomy algebra at each point (in the corresponding comparison fibres). For a smooth representative it is contained in the ambient holonomy algebra. Moreover
\[
 R(\mathfrak p_{[X]})\subseteq\h,\qquad [\widehat R]=e^{(2-n)\omega}[R]\quad(\widehat g=e^{2\omega}g),
\]
where brackets denote the class modulo the parallel tractor holonomy bundle, and changing the critical metric coefficient by $S$ changes $R$, in a fixed scale and common frame along the cone, by the tensor
\[
 S\longmapsto -\frac{m!}{2}\,S^{ij}(X\wedge Z_i)\otimes(X\wedge Z_j).
\]
Here $S^{ij}=g^{ik}g^{jl}S_{kl}$ and the pairing on bivectors is $-\tr(ab)/2$.
\end{thm}

\begin{proof}
By Proposition~\ref{YMdevelopment} the formal holonomy is generated by the holonomy along the cone and the values of $A_{m-1}$. For analytic representatives $\mathfrak b_z=\h_{\mathrm{for}}=\operatorname{Lie}\mathrm{Hol}_z(\widetilde\nabla)$ by Section~\ref{sec:holonomyA}. For smooth representatives $\mathfrak b_z$ can be strictly smaller than $\h_{\mathrm{for}}$.

Put $k=m-1$ and denote classes modulo $\h$ by brackets. By the recursion,
\[
 [A]=\rho^k[A_k]+O(\rho^{k+1}),\qquad
 [F]=k\rho^{k-1}d\rho\wedge[A_k]+O(\rho^k).
\]
At order $k-1$ ordinary and covariant derivatives of the curvature agree modulo $\h$: the correction terms involve lower curvature derivatives and endomorphism connection derivatives of orders below $k$. Consequently, along the cone,
\[
 [\widetilde\nabla^{k-1}\widetilde R]
 =k!(d\rho)^{\otimes(k-1)}\otimes(d\rho\wedge[A_k]).
\]
In particular
\begin{equation}\label{Brow}
 R(\mathfrak p_{[X]})\subseteq\h,\qquad R(Y,Z_i)\equiv k! A_{k,i}\pmod{\h}.
\end{equation}
Here $\mathfrak p_{[X]}=X\wedge V+\Lambda^2Z(TM)$. Covariant differentiation preserves the algebraic curvature symmetries and the vanishing Ricci contraction. Hence $R\in\R_0$, and the displayed identities give the reconstruction formula.

For $\widehat g=e^{2\omega}g$, evaluation on the new scale section rescales the endomorphism-valued tractor tensor $\widetilde\nabla^{m-2}\widetilde R$ by $e^{-m\omega}$: its $m$ vector arguments each have homogeneity $-1$. In the common tractor identification $\widehat Y\equiv e^{-\omega}Y\pmod{X^\perp}$. Inserting a cone-tangent vector in any derivative argument gives zero modulo $\h$ by the preceding identity. Thus $[\widehat R]=e^{(2-n)\omega}[R]$.

For the variation, the relevant connection coefficients at $t=1$ are
\begin{align*}
 \widetilde\nabla_iY&=\tfrac12(G^{-1}G')^a{}_iZ_a,\\
 \widetilde\nabla_iZ_j&=\Gamma(G)^a{}_{ij}Z_a-\tfrac12G'_{ij}X
                         +(-G_{ij}+\rho G'_{ij})Y,\\
 \widetilde\nabla_iX&=Z_i.
\end{align*}
For $\delta G=\rho^m S+O(\rho^{m+1})$, the change of transversely parallel frame starts at degree $m$, since its connection in the transverse parallel frame changes at degree $m-1$. The degree-$k$ change in the spatial connection sends $Y$ to $(m/2)Z(S_i^\sharp)$ and $Z_j$ to $-(m/2)S_{ij}X$. Thus
\begin{equation}\label{var}
 \delta A_{k,i}=-\tfrac m2 X\wedge Z(S_i^\sharp),\qquad
 \delta R=-\tfrac{m!}{2}\,S^{ij}(X\wedge Z_i)\otimes(X\wedge Z_j).
\end{equation}
Indeed $\langle X\wedge Z_a,Y\wedge Z_i\rangle=g_{ai}$ and the lower curvature and connection jets agree. Thus the same leading-jet argument applies to the difference without taking a quotient, and the other rows are unchanged. For a change of the $m$th derivative instead of the Taylor coefficient the factor in $\delta R$ is $-1/2$. The calculation does not require the divergence condition on the trace-free variation. The critical curvature variation is given in \cite[Proposition~6.6]{FG12} (see also \cite[Section~3]{GH08} for the modified ambiguity tensor). The critical-order propagation for parallel tractor extensions was observed in \cite[Theorem~1.4 and the subsequent discussion]{GW12}.
\end{proof}

\begin{samepage}
\noindent The three critical orders in Theorem~\ref{reconstruct} are related as follows. Write $R^{(r)}=(\widetilde\nabla^r\widetilde R)(Y,\ldots,Y;\,\cdot,\cdot)$ along the scale section, so $R=R^{(m-2)}$.
\par\smallskip
{\centering
\begin{tikzpicture}[x=1cm,y=.70cm,every node/.style={font=\small},
 rel/.style={-{Stealth[length=2mm]},semithick}]
 \fill[black!8] (5.0,-2.95) rectangle (7.8,0.35);
 \node at (3.25,0.68) {Lower orders};
 \node at (6.4,0.68) {Critical order};
 \node at (9.55,0.68) {Higher orders};
 \node[anchor=east] at (1.25,0) {Metric};
 \node[anchor=east] at (1.25,-1.2) {Connection};
 \node[anchor=east] at (1.25,-2.4) {Curvature};
 \node at (3.25,0) {$g,g_1,\ldots,g_{m-1}$};
 \node (gm) at (6.4,0) {$g_m$};
 \node at (9.55,0) {$g_{m+1},\ldots$};
 \node at (3.25,-1.2) {$A_0,\ldots,A_{m-2}$};
 \node (ak) at (6.4,-1.2) {$A_{m-1}$};
 \node at (9.55,-1.2) {$A_m,\ldots$};
 \node at (3.25,-2.4) {$R^{(r)},\ 0\le r<m-2$};
 \node[inner sep=1pt] (rk) at (6.4,-2.4) {$R^{(m-2)}$};
 \node at (9.55,-2.4) {$R^{(r)},\ r>m-2$};
 \draw[rel] (gm) -- (ak);
 \draw[rel] (ak) -- (rk);
 \node[align=center] at (3.25,-3.85) {$\h$-valued};
 \node[align=center,inner sep=1pt] (gen) at (6.4,-3.85) {generation of $\h_{\mathrm{for}}$\\[-1pt] together with $\h$};
 \node[align=center] at (9.55,-3.85) {$\h_{\mathrm{for}}$-valued};
 \draw[rel] (rk.south) -- (gen.north);
\end{tikzpicture}
\par}\smallskip
The last line refers to the connection coefficients and curvature jets in the comparison frame. The critical coefficient is subject to the Ricci and divergence equations.
\end{samepage}

In odd dimension the non-resonant recursion gives equality of analytic ambient and tractor holonomy. In even dimension we extend the curvature arguments by parallel transport along the transverse geodesics. Then
\[
 R(Y,Z_i)=(\widetilde\nabla^{m-2}\widetilde R)
 (\underbrace{Y,\ldots,Y}_{m-2};Y,Z_i)
\]
has $m-1$ transverse arguments, one more than allowed in \cite[(1-4)]{CGGH16}. This is the first transverse order at which the ambient ambiguity enters the holonomy comparison.

Pointwise, $\mathfrak b_z$ is generated by $\mathfrak a_x$ and the images of $R$ and all its tangential tractor covariant derivatives at $x$. Indeed, in a frame parallel along coordinate rays from $x$ the Taylor coefficients of the tractor connection generate $\mathfrak a_x$ by the radial curvature identity. Apply the same recursion to the full tangential Taylor series, using \eqref{Brow} at the critical order. The converse follows by differentiating the restricted curvature jet along the cone, since derivatives of its inputs contribute only lower ambient curvature derivatives. Neither argument uses curvature completion.

\paragraph{Rigidity.}
For any symmetric curvature operator $R$ with $R(\mathfrak p_{[X]})\subseteq\h$ and $\im R\subseteq\hprescribed$, one has
\begin{equation}\label{rigiditysymmetry}
 R(\h^\perp)\subseteq \mathfrak p_{[X],+}\cap\hprescribed.
\end{equation}
Indeed $\pair{R(a)}{u}=\pair{a}{R(u)}=0$ for $a\in\h^\perp$, $u\in \mathfrak p_{[X]}$. Thus $\hprescribed_{[X]}^1=0$ implies $\im R\subseteq\h$. For analytic ambient metrics Theorem~\ref{reconstruct} and analytic continuation recover \cite[Proposition~4.4]{H26B}.

\section{Extending a holonomy reduction}\label{sec:extension}
Suppose the Fefferman--Graham obstruction vanishes. Relative to a formal Ricci-flat reference metric (local existence is recalled below), Theorem~\ref{reconstruct} reduces extension of the prescribed holonomy reduction to two lifting problems. First we lift the critical curvature to the parallel algebra bundle by a correction in the symmetric square of $\mathcal A^1$. Then we require the correction to be divergence-free, so that it comes from an admissible metric ambiguity. Proposition~\ref{liftingpropA} relates the two problems. An admissible lift determines the formal metric.

\subsection{The algebraic lifting problem}
Let $\Hprescribed\supseteq\mathcal H$ be a parallel Lie subalgebra bundle, $\mathcal Q=\mathcal A/\Hprescribed$ the quotient bundle with its induced tractor connection and $\pi:\mathcal A\to\mathcal Q$ the quotient map. For a reference formal Ricci-flat metric define
\[
 a\in\Gamma((T^*M\otimes\mathcal Q)[2-n]),\qquad
 a_i=\frac{2}{m!}[R(Y,Z_i)]=\frac{2}{m}[A_{m-1,i}]
\]
in a scale, where brackets denote the class modulo $\Hprescribed$. By Theorem~\ref{reconstruct}, the critical curvature class is a section of $\operatorname{Hom}(\mathcal A,\mathcal Q)[2-n]$ vanishing on $\mathcal A^0$. The bivectors $Y\wedge Z_i$ represent the scale-independent classes of $-e_i$ under the soldering isomorphism, since $(Y\wedge Z_i)X=-Z_i$. Thus $a$ has weight $2-n$, and $\pair{\iota(\alpha)}{Y\wedge Z_i}=\alpha(e_i)$.

Put $j_0=\pi\circ\iota$ and let $J=\mathrm{id}\otimes j_0$ on symmetric trace-free tensors, where in a scale $\iota(\alpha)=X\wedge Z(\alpha^{\sharp_g})$. By \eqref{var}, changing the critical coefficient by $S$ gives a preserving metric precisely when the change is admissible and
\[
 J(S)=a.
\]
Here $S$ is a section of $(S^2_0T^*M)[2-n]$: the leading-jet argument for the difference of two normal forms gives the weight $2-n$ without taking a quotient, since all the lower jets of the difference vanish. Under the insertion $\iota$, the variation in \eqref{var} is a section of $(S^2_0\mathcal A^1)[2-n]$ embedded in $(S^2\mathcal A)[2-n]$. Changing the reference by an admissible critical coefficient variation $S_0$ replaces $a$ by $a-J(S_0)$.

We will use the following consequence of the curvature completion theorem. Let $\mathfrak a\subseteq\mathfrak b\subseteq\g$ be Lie subalgebras. If $[X]$ belongs to the completion locus of $\mathfrak a$ and $R\in\mathcal K_0(\mathfrak b)$ satisfies $R(\mathfrak p_{[X]})\subseteq\mathfrak a$, then
\begin{equation}\label{relativecompletionA}
 R\in\mathcal K_0(\mathfrak a)+S^2_0\mathfrak b_{[X]}^1.
\end{equation}
Indeed the curvature completion theorem \cite[Theorem~A]{H26B} gives $R=H+N$ with $H\in\mathcal K_0(\mathfrak a)$ and $N\in S^2_0\mathfrak p_{[X],+}$. Since $N=R-H\in\mathcal K_0(\mathfrak b)$, the kernel assertion of the same theorem applied to $\mathfrak b$ gives \eqref{relativecompletionA}. No regularity of $\mathfrak b$ is needed.

There is also a direct description of the complementary correction on the completion locus of the prescribed algebra $\mathfrak b=\hprescribed$. In the grading determined by $X,Y$, put $T_0=\langle X,Y\rangle^\perp$ and write $\mathfrak b_{[X]}^1=X\wedge D_0$. The projection of $\mathfrak b^\perp$ to the opposite degree is $Y\wedge D_0^\perp$: its annihilator under the pairing of the outer degrees is exactly $\mathfrak b_{[X]}^1$. For $w\in D_0^\perp$ choose $q_w\in\mathfrak b^\perp$ projecting to $Y\wedge w$. In the decomposition $R=H+N$ of the completion theorem,
\begin{equation}\label{complementaryliftA}
 N(Y\wedge w)=R(q_w).
\end{equation}
Here $H$ annihilates $\mathfrak b^\perp$ by symmetry, and $N$ annihilates $\mathfrak p_{[X]}$, so the formula is independent of the choice of $q_w$. The values lie in $\mathfrak p_{[X],+}$. They determine the symmetric correction modulo $S^2\mathfrak b_{[X]}^1$, since a symmetric tensor on $\mathfrak p_{[X],+}$ whose contraction with $D_0^\perp$ vanishes is supported on $D_0$. Existence of the trace-free correction is the completion theorem, not an additional extension assumption. For a proper algebra on its regular locus the remaining symmetric square is already trace-free. The ordinary metric correction is obtained from $N$ by multiplying by $2/m!$ and undoing the insertion in \eqref{var}. This gives a local smooth or analytic formula on constant-rank charts in the completion locus, using a local right inverse of the projection. At regular rank-zero fixed lines we use the constant-rank argument below instead.

The space of pointwise corrections, when non-empty, is affine with translation space
\[
 (S^2_0\mathcal A^1)[2-n]\ \cap\ (S^2\Hprescribed)[2-n]
 =(S^2_0(\Hprescribed^1))[2-n].
\]
The trace is taken using the conformal metric under the identification with $T^*M$; it vanishes on the whole symmetric square of the intersection for proper $\hprescribed$ on its regular locus.

\subsection{The differential lifting problem}
The connection divergence equation in \eqref{radialYM} gives $\Div^\nabla a=0$.

\begin{prop}[Differential lifting diagram]\label{liftingpropA}
On the regular locus of a proper parallel algebra bundle $\Hprescribed\supseteq\mathcal H$, the following diagram commutes, its rows are exact at their first two terms and its vertical maps are conformally invariant differential operators (no surjectivity onto the right-hand bundles is asserted). Here $\mathcal Q$ carries the induced tractor connection.
\begin{equation}\label{liftingdiagram}
\begin{tikzcd}[column sep=large,row sep=large]
 (S^2\mathcal F_{\Hprescribed})[2-n] \arrow[r,hook] \arrow[d,"\Div_{\mathcal F_{\Hprescribed}}"'] &
 (S^2_0T^*M)[2-n] \arrow[r,"J"] \arrow[d,"\Div"] &
 (T^*M\otimes\mathcal Q)[2-n] \arrow[d,"\Div^\nabla"]\\
 \mathcal F_{\Hprescribed}[-n] \arrow[r,hook] & T^*M[-n] \arrow[r,"j_0"] & \mathcal Q[-n]
\end{tikzcd}
\end{equation}
In particular the ordinary divergence restricts to the indicated operator on the symmetric square of $\mathcal F_{\Hprescribed}$.
\end{prop}
\begin{proof}
Exactness follows from the kernel identity and total isotropy on the regular locus in \cite[Theorem~A]{H26B}. The vertical maps in the middle and on the right are conformally invariant divergences. Indeed for $\Upsilon=d\omega$, a symmetric covariant trace-free tensor $S$ of weight $w$ satisfies
\[
 \widehat\nabla^a\widehat S_{ab}
 =e^{(w-2)\omega}\big(\nabla^a S_{ab}+(w+n-2)\Upsilon^a S_{ab}\big).
\]
For a weighted $\mathcal Q$-valued one-form $a$, using the scale-independent connection on $\mathcal Q$, one has
\[
 \widehat{\Div}^{\nabla}\widehat a
 =e^{(w-2)\omega}\big(\Div^\nabla a+(w+n-2)\Upsilon^a a_a\big).
\]
In both cases $w=2-n$ gives invariance with weight $-n$.

Commutativity is the formal adjoint of the compatibility of the adjoint tractor connection with the conformal Killing operator $K:\Gamma(TM)\to\Gamma((S^2_0T^*M)[2])$. For $s\in\Gamma(\mathcal A)$,
\[
 K(\Pi(s))=\operatorname{tf\,sym}\big(\Pi(\nabla s)^\flat\big).
\]
In a Weyl splitting the difference before taking the trace-free symmetric part is the conformal action of the degree-zero component on $TM$ (cf.\ \cite[Section~5.1]{CS09}). Since $\iota$ is the negative pairing-dual of $\Pi$, taking formal adjoints gives
\[
 \Div^\nabla((\mathrm{id}\otimes\iota)S)=\iota(\Div S).
\]
Here the weight $2-n$ is dual to the weight $2$ of the conformal Killing operator, with both tensor indices contracted and the result a density of weight $-n$. Since $\pi$ is parallel,
\begin{equation}\label{div}
 \Div^\nabla J(S)=\pi\iota(\Div S)=j_0(\Div S).
\end{equation}
By exactness, the middle divergence therefore restricts to the left-hand bundles. This also proves invariance of the restricted operator and commutativity of the left square.
\end{proof}

For the local existence argument we fix a scale, raise both indices of the critical coefficient variation $S$ and write $\D=\D_{\Hprescribed}$ and
\[
 j(w)=[X\wedge Z(w)],\qquad J(S)_i=j(g_{ia}S^{ab}\partial_b),
 \qquad \D=\ker j.
\]
In the following local calculations $S$ denotes the contravariant representative in the chosen scale; \eqref{div} reads $\Div^\nabla J(S)=j(\Div S)$ in this notation.
In this scale the left-hand operator is $\Div_\D:\Gamma(S^2\D)\to\Gamma(\D)$. For $\hprescribed=\g$ the quotient vanishes, and the kernels are $S^2_0TM$ and $TM$.

\begin{prop}[Geodesic invariance of the distribution]\label{movinggeodesic}
On the regular locus of a proper parallel Lie subalgebra bundle $\Hprescribed\supseteq\mathcal H$, the distribution $\D=\D_{\Hprescribed}$ corresponding to $\Hprescribed^1$ is totally isotropic and geodesically invariant. Its symmetric second fundamental form vanishes, i.e.
\[
 D_u v+D_v u\in\Gamma(\D),\qquad u,v\in\Gamma(\D),
\]
in every scale $g$. Equivalently, the geodesic spray of any metric in the conformal class is tangent to the subbundle $\D\subset TM$.
\end{prop}
\begin{proof}
Total isotropy follows from \cite[Theorem~A]{H26B}. In a scale, for $u\in\Gamma(\D)$, parallelism of $\Hprescribed$ gives
\begin{align*}
 \nabla_u(X\wedge Z(u))
 &=Z(u)\wedge Z(u)+X\wedge Z(D_u u)-g(u,u)X\wedge Y\\
 &=X\wedge Z(D_u u)\in\Gamma(\Hprescribed^1).
\end{align*}
Thus $D_u u\in\Gamma(\D)$ and polarisation gives the assertion. This argument applies in every scale.
In a local frame of $\D$ the transverse acceleration of a curve with velocity $w\in\D$ is the symmetric transverse second fundamental form evaluated on $(w,w)$. Its vanishing is precisely tangency of the geodesic spray to $\D$.
\end{proof}
Geodesic invariance implies neither integrability nor Levi-Civita parallelism. The symbol of the restricted divergence is contraction by the covector restricted to $\D$. In particular the positive-rank regular-orbit theorem does not turn this equation into an ordinary differential equation on a higher-dimensional distribution; the Cauchy argument below is needed. Only in rank one is the equation a transport equation.

\paragraph{The compatibility class.}\label{differentiallifting}
We work with local sections, or with germs at a singular point, replacing the left terms of the diagram by the kernels of $J$ and $j$. For $a\in\im J\cap\ker\Div^\nabla$ choose $J(S_0)=a$. By \eqref{div}, $\Div S_0\in\ker j$, and the class
\[
 \delta(a)=[\Div S_0]\in \ker j/\Div(\ker J)
\]
is independent of $S_0$. A divergence-free lift exists if and only if $\delta(a)=0$; all such lifts differ by $\ker J\cap\ker\Div$. On the regular locus the kernels are section spaces of vector bundles.

By \cite[Theorem 3.10 and Remark 3.12]{FG12} the formal normal forms in a fixed scale are parametrised by the critical coefficient $g_m$: the trace of $g_m$ and the divergence of the ambiguity $m!\operatorname{tf}(g_m)$ are prescribed. Thus the translation space consists of trace-free divergence-free symmetric two-tensors. The divergence equation on trace-free symmetric two-tensors is locally solvable for smooth and for analytic data (Appendix~\ref{app:divergence}). Hence an admissible reference metric exists locally whenever the obstruction vanishes.

\subsection{Existence and parametrisation}
\begin{mainresult}{C}{Formal extension and parametrisation}\label{formalmain}
Let $(M,c)$ be smooth and obstruction-flat of even dimension $n\ge4$, and let $\Hprescribed\supseteq\mathcal H$ be a parallel Lie subalgebra bundle. In a neighbourhood of each $\hprescribed$-regular point there is a formal Ricci-flat ambient metric preserving the reduction to $\hprescribed$. For proper $\hprescribed$, in a fixed scale the preserving normal forms constitute an affine space in the critical coefficient, modelled on
\[
 \ker\big(\Div:\Gamma^\infty(S^2\D_{\Hprescribed})\longrightarrow\Gamma^\infty(\D_{\Hprescribed})\big).
\]
Here $\D_{\Hprescribed}\subset TM$ corresponds to $\hprescribed_{[X]}^1$ via the metric identification above. If its regular rank is $r>0$, the local family is parametrised, after a choice of transverse hypersurface and splitting, by $r(r-1)/2$ arbitrary smooth functions of $n$ variables and $r$ smooth functions of $n-1$ variables. In rank zero the formal metric is unique. For $\hprescribed=\g$ the translation space is the kernel of divergence on trace-free symmetric two-tensors.

For analytic structures and analytic data the same formal statements hold with analytic sections.
\end{mainresult}

\begin{proof}[Proof of Theorem~\ref{formalmain}]
For $\hprescribed=\g$ the assertion follows from the reference construction and normal-form theory. Otherwise take a formal reference metric and let $a$ be the section defined above. We have $\Div^\nabla a=0$ and must solve $J(S)=a$, $\Div S=0$.

\emph{Algebraic lifting.} On the dense algebraic open set $Q_{\rm comp}(\hprescribed)$ of \cite[Theorem~A]{H26B},
\[
 \{R\in\R_0:R(\mathfrak p_{[X]})\subseteq\hprescribed\}
     =\mathcal K_0(\hprescribed)+S^2_0\mathfrak p_{[X],+}.
\]
By \eqref{Brow} and \eqref{var}, $a\in\im J$ there. By the model comparison of \cite[Section~3]{H26B} the corresponding locus in $M$ is dense: at the centre of a radial parallel tractor frame the derivative of the canonical-line map is the soldering isomorphism. On the minimum-rank locus $J$ has constant rank by the kernel identity. Thus its image contains $a$ by continuity, and a local splitting gives a smooth, resp.\ analytic, lift $S$. We use density for this particular section, not for arbitrary curvature tensors at exceptional algebraic lines.

\emph{Differential lifting.} By the commutative diagram \eqref{liftingdiagram}, $\Div S$ takes values in $\D$. We may change $S$ by any section of $S^2\D$ without changing $J(S)$. Thus it remains to solve
\[
 \Div_{\D} T=-\Div S,\qquad T\in\Gamma(S^2\D).
\]
For $r=0$ both kernels vanish, so the lift is unique and divergence-free. For $r>0$ the symbol $T\mapsto T(\eta,\cdot)$ is surjective precisely when $\eta|_\D\ne0$ (choose this as first basis covector). For proper $\hprescribed$ of positive rank choose a local defining function $s$ with $ds|_\D\ne0$ and an auxiliary positive-definite metric $h$ on $\D$ such that $e=(ds|_\D)^{\sharp_h}$ is unit. Use the ansatz
\[
 T(u)=e\otimes u+u\otimes e+h(e,u)h^{-1},\qquad u\in\Gamma(\D).
\]
The symbol of the resulting equation on $u$ is
\[
 A(\eta)u=\eta(e)u+\eta(u)e+h(e,u)(\eta|_\D)^{\sharp_h}.
\]
It is $h$-symmetric and $A(ds)=\mathrm{id}+2e\otimes h(e,\cdot)$ is positive definite. The local Cauchy theorem for linear symmetric hyperbolic systems \cite{Tay11} gives a unique smooth solution for arbitrary smooth initial data; for analytic data we use Cauchy--Kowalevski.

The image of the ansatz is a complement to the kernel of contraction by $ds$ in $S^2\D_{\Hprescribed}$. A freely prescribed section of the kernel, of rank $r(r-1)/2$, contributes to the forcing term. This gives the parametrisation and allows arbitrary values of homogeneous solutions at the centre. For $r=1$ the equation is a transport equation. No integrability of $\D$ is required.

Now $J(S+T)=a$ and $\Div(S+T)=0$. Thus \cite[Theorem 3.10]{FG12} gives a formal metric preserving $\hprescribed$ by Theorem~\ref{reconstruct}. The translation space is $\ker J\cap\ker\Div$.
\end{proof}

\begin{prop}[Analytic extension and parametrisation]\label{preserve}
Suppose that the conformal structure and the reduction in Theorem~\ref{formalmain} are real-analytic. In a neighbourhood of each $\hprescribed$-regular point the formal normal forms of Theorem~\ref{formalmain} with analytic coefficients converge to Ricci-flat ambient metrics preserving the reduction. Conversely every such analytic germ determines one of these formal normal forms. The local family is unique precisely in rank zero. For $\hprescribed=\g$, splitting the trace-free divergence equation at any non-zero conormal gives $n(n+1)/2-1-n$ free analytic functions of $n$ variables and $n$ of $n-1$ variables.
\end{prop}
\begin{proof}
By Appendix~\ref{analyticconvergence} the formal metrics converge, and by Theorem~\ref{reconstruct} their holonomies lie in $\hprescribed$. The converse follows by Taylor expansion and analytic uniqueness. For the full orthogonal algebra the surjective trace-free divergence symbol gives a splitting with the indicated number of free components; Cauchy--Kowalevski applies to the remaining $n$ components. For proper algebras the parametrisation is that of Theorem~\ref{formalmain}.
\end{proof}

\subsection{Equality of infinitesimal holonomies}\label{sec:equalityA}
By \cite[Theorem~1.1]{CGGH16} we have $\mathfrak a_x\subseteq\mathfrak b_z$ for every ambient metric. To obtain equality we apply Theorem~\ref{formalmain} to the tractor holonomy bundle itself.

\begin{mainresult}{A}{Equality of infinitesimal holonomies}\label{infequalityA}
\infholstatement{\operatorname{ev}_z(\mathfrak{hol}_x)}
\end{mainresult}
\begin{proof}
Linear independence of finitely many curvature derivatives persists locally. Hence $x\mapsto\dim\mathfrak a_x$ is lower semicontinuous and locally constant on a dense open set. There the $\mathfrak a_x$ form a parallel subbundle, since a local frame consists of iterated covariant derivatives of curvature and further differentiation takes values in the same bundle. It contains the curvature, so Ambrose--Singer gives $\h\subseteq\mathfrak a_x$ on each sufficiently small connected patch. The reverse inclusion always holds.

On the dense open regular locus of this bundle, Theorem~\ref{formalmain} with $\Hprescribed=\mathcal H$ gives locally a formal metric with $\h_{\mathrm{for}}\subseteq\h$. By Borel's theorem it has a smooth representative, Ricci-flat to infinite order along the cone. For any such representative
\[
 \mathfrak a_x\subseteq\mathfrak b_z\subseteq\h_{\mathrm{for}}\subseteq\h=\mathfrak a_x .
 \qedhere
\]
\end{proof}

All parallel tractor tensors extend simultaneously for this choice of ambient metric. Indeed, in a tractor frame obtained by parallel transport along coordinate rays, their components are constant and are annihilated by $\h$. Extend the frame by transverse parallel transport. The connection coefficients are then $\h$-valued to all orders, so the same components define fields parallel to infinite order along the cone. The argument applies equally to a tuple annihilated by $\hprescribed$ whenever the formal metric preserves the reduction to $\hprescribed$.

For real-analytic data we apply Proposition~\ref{preserve} with $\Hprescribed=\mathcal H$ in a neighbourhood of each regular point. The resulting Ricci-flat ambient metric has holonomy algebra contained in $\h$, and Theorem~\ref{reconstruct} gives the reverse inclusion. The extensions are then parallel in a neighbourhood of the cone. For smooth data, exact Ricci-flatness and control of the holonomy of a smooth representative require additional arguments.

\begin{rema}[Smooth Taylor series and actual holonomy]\label{smoothcounter}
On the flat Lorentzian conformal structure $g=2du\,dv+\sum dx_a^2$ put $g_\rho=g+\phi(\rho)du^2$, with $\phi=e^{-1/\rho^2}$ for $\rho>0$ and zero otherwise. The series is flat and Ricci vanishes to infinite order, but $\widetilde\Ric_{uu}=\rho\phi''-(m-1)\phi'$ is non-zero arbitrarily close to the cone. Thus for smooth metrics that are Ricci-flat to infinite order, even agreement to infinite order along the cone need not amount to agreement of holonomy.

For agreement to infinite order at a single point we can even take both metrics to be Ricci-flat. Put $g_\rho=g+\rho^m\chi(u)du^2$ with $\chi(u)=e^{-1/u^2}$ for $u>0$ and zero otherwise. The same Ricci equations vanish identically, since the slice is flat and the mixed divergence vanishes. At $u=0$ all point jets are flat, but the critical transverse curvature is non-zero arbitrarily close, so actual germ holonomy is non-zero. For smooth Ricci-flat ambient metrics it remains open in general whether the full Taylor series along the cone determines the local holonomy algebra.

The existence of a smooth Ricci-flat metric with prescribed Taylor data is a separate question. Indeed in the pp-wave subclass with definite transverse metric a two-sided exact solution with ambiguity $\rho^m F(u,x)du^2$ requires $F$ analytic in $x$ for fixed $u$: after writing $H=\rho^m V$ in the equation $\rho H''-(m-1)H'-\frac12\Delta_x H=0$ and setting $\rho=-|y|^2/2$, the smooth radial lift of $V$ is harmonic in $(y,x)$ for $y\in\mathbb R^{2m+2}$. Arbitrary smooth admissible ambiguities therefore need not have exact representatives within this subclass.
\end{rema}

\section{Realisation of prescribed ambient holonomy}\label{larger}
Let $(M,c)$ be obstruction-flat, of even dimension $n=2m\ge4$. Theorem~\ref{formalmain} gives a formal ambient metric with holonomy contained in $\hprescribed$ locally on the $\hprescribed$-regular locus. We now ask when we can obtain equality while retaining any prescribed finite jet of a metric preserving the reduction.

\subsection{The realisation criterion and finite jets}\label{sec:criterionA}
By algebraic curvature completion, all holonomy added to $\h$ comes from the ideal $\mathfrak j(\hprescribed)$ of Section~\ref{sec:holonomyA}. We use this ideal to express the rank condition in Theorem~\ref{main} and construct variations of the critical curvature which generate the required enlargement. We compare algebras on a fixed connected base patch in a common tractor fibre. For local realisation both holonomy algebras are understood germwise. In the analytic case the holonomy algebra is unchanged on shrinking connected neighbourhoods \cite[Ch.~II]{KN63}.

\begin{mainresult}{B}{Realisation of ambient holonomy}\label{main}
At every $\h$-regular point some formal ambient metric has formal holonomy $\h$. More generally a prescribed $\hprescribed\supseteq\h$ occurs locally as formal holonomy on a dense open set if and only if
\begin{equation}\label{span}
                    \hprescribed=\h+\mathfrak j(\hprescribed).
\end{equation}
Realisation at even one point implies \eqref{span}. Conversely, if \eqref{span} holds, $\hprescribed$ occurs at every $\hprescribed$-regular point. There one may retain any finite jet at the point of an existing preserving formal metric. In particular full orthogonal formal holonomy occurs at every point with this finite-jet freedom. For analytic data and analytic parallel Lie subalgebra bundles all these assertions hold for actual analytic ambient metrics and their holonomy algebras. The largest holonomy algebra realised inside $\hprescribed$ at its regular points is $\h+\mathfrak j(\hprescribed)$. In fact, on any fixed comparison domain (with its tractor holonomy $\h$) the preserving formal normal forms for $\hprescribed$ and for $\h+\mathfrak j(\hprescribed)$ coincide, also for smooth data and across rank jumps.
\end{mainresult}
For existence at singular points see Appendix~\ref{removabilityA}.

\begin{proof}[Proof of necessity in Theorem~\ref{main}]
Suppose the metric preserves $\hprescribed$. By Theorem~\ref{reconstruct}, $\im R\subseteq\hprescribed$. At a common generic point \eqref{relativecompletionA} gives $R=H+N$, with $H\in\mathcal K_0(\h)$ and $N\in S^2_0\hprescribed_{[X]}^1$. By density and reconstruction,
\[
 \h_{\mathrm{for}}\subseteq\h+\mathfrak j(\hprescribed)
\]
even at an exceptional point. Since $\mathfrak j(\hprescribed)$ is a normaliser-invariant ideal of $\hprescribed$, $\mathfrak l=\h+\mathfrak j(\hprescribed)$ is the model algebra of a parallel Lie subalgebra bundle. Every $\hprescribed$-preserving form therefore preserves $\mathfrak l$; the reverse implication is immediate. Moreover $\mathfrak l_{[X]}^1=\hprescribed_{[X]}^1$ at every $\hprescribed$-regular line, since $\hprescribed_{[X]}^1\subseteq\mathfrak j(\hprescribed)$. Thus the ambiguity bundles there coincide. Failure of \eqref{span} persists locally since, up to parallel transport, local tractor holonomy can only decrease at nearby points.

To see the equivalence with the criterion in the introduction, let $\h\subseteq\mathfrak k\subseteq\hprescribed$. If $r(\mathfrak k)=r(\hprescribed)$, then $\mathfrak k_\ell^1=\hprescribed_\ell^1$ on the common regular locus by inclusion. Hence $\mathfrak j(\hprescribed)\subseteq\mathfrak k$ by Section~\ref{sec:holonomyA}. Thus \eqref{span} forces $\mathfrak k=\hprescribed$. Conversely, $\mathfrak l=\h+\mathfrak j(\hprescribed)$ has the same generic rank as $\hprescribed$ by the preceding paragraph, so the strict rank inequality forces \eqref{span}.
\end{proof}

For sufficiency in Theorem~\ref{main} we prove the following refinement.

\begin{prop}[Freedom with a fixed jet]\label{jet}
Under the hypotheses of Theorem~\ref{main}, suppose a germ admits a preserving formal metric. If the centre is $\hprescribed$-regular, one can realise exactly $\h+\mathfrak j(\hprescribed)$ as formal holonomy keeping any finite jet of this metric at the centre. If the given preserving metric and the parallel Lie subalgebra bundle are analytic, the realisation can be taken analytic. Along a suitable affine line of admissible ambiguities at most $\dim(\h+\mathfrak j(\hprescribed))-\dim\h$ parameters fail to do so whenever the rank is positive.
\end{prop}
\begin{proof}
For rank zero the upper bound suffices. In positive rank we construct a variation $T$ of the raised critical coefficient whose first non-zero homogeneous term at the centre $x$ has full permitted rank in some direction. We may prescribe its degree $L$ arbitrarily large. This suffices to retain the given metric jet, since each normal-form coefficient uses only finitely many derivatives of the ambiguity.

For a proper algebra choose a coordinate $y$ on the initial hypersurface of the Cauchy problem in the proof of Theorem~\ref{formalmain}, vanishing at $x$. In a frame of $\D_{\Hprescribed}$ prescribe $y^L I_r$ as the contravariant symmetric matrix of $T$ there. For $\hprescribed=\g$ with analytic data prescribe $y^L$ times the symmetric tensor of the invertible endomorphism with diagonal $(1,\ldots,1,1-n)$ in an analytic pseudo-orthonormal frame. Choose an analytic splitting as in Proposition~\ref{preserve}. Project onto the two summands of the Cauchy splitting, extending the free component with the same factor $y^L$. Successive normal differentiation of the divergence equation gives vanishing of every derivative of total order $<L$ at $x$. The required rank follows by restriction to the hypersurface.

For $\hprescribed=\g$ with smooth data, Lemma~\ref{app:jets} gives a trace-free divergence-free tensor $T$ whose first non-zero homogeneous term has degree $L$ and is invertible in some direction.

By Theorem~\ref{reconstruct}, adding $\lambda T$ to the raised critical coefficient gives
\[
 R_\lambda=R_0+\lambda N,\qquad
 N=-\tfrac{m!}{2}(X\wedge Z)^{\otimes2}T .
\]
In a tractor frame obtained by parallel transport along coordinate rays from $x$, the images of the Taylor coefficients of $N$ at $x$ span precisely $\mathfrak j(\hprescribed)$. Indeed, let $K$ be the fraction field of $\mathbb R[[q^1,\ldots,q^n]]$ and $\ell$ the formal canonical line. The Taylor series of $T$ gives an invertible matrix over $K$ in a frame of $\D_{\Hprescribed}$ (of $TM$ for $\hprescribed=\g$), since its leading term is invertible in some direction. Thus the Taylor series $\widehat N$ satisfies
\begin{equation}\label{jetimageA}
 \im_K\widehat N=(\hprescribed\otimes K)\cap\mathfrak p_{\ell,+}.
\end{equation}
All coefficients have image in $\mathfrak j(\hprescribed)$ by regularity on the patch. Conversely, a linear functional annihilating their images vanishes on the right hand side of \eqref{jetimageA}. The canonical-line map has invertible differential at $x$, so substitution embeds the rational function field of the quadric in $K$. Applying the functional to a rational frame of the generic intersection therefore gives zero identically. Hence the functional annihilates $\mathfrak j(\hprescribed)$ by Section~\ref{sec:holonomyA}.

Put $\mathfrak l=\h+\mathfrak j(\hprescribed)$ and $d=\dim(\mathfrak l/\h)$. By Theorem~\ref{reconstruct} the Taylor coefficients of $R_\lambda$ have image in the formal holonomy algebra on every neighbourhood of $x$. This algebra is contained in $\mathfrak l$ by the upper bound. Choose $d$ evaluations of Taylor coefficients of $N$ giving a basis modulo $\h$. In this basis the corresponding evaluations for $R_\lambda$ have determinant a monic polynomial in $\lambda$ of degree $d$. Except for at most $d$ parameters the formal holonomy algebra is therefore $\mathfrak l$. In the analytic case Proposition~\ref{preserve} gives actual Ricci-flat metrics with this holonomy.
\end{proof}

\begin{proof}[Completion of the proof of Theorem~\ref{main}]
Theorem~\ref{formalmain} and Proposition~\ref{jet} give sufficiency, with convergence in the analytic case by Proposition~\ref{preserve}. In particular, $\mathfrak j(\g)=\g$ since it is a non-zero ideal in a simple algebra. For the converse in the finite-jet assertion of the introduction, agreement to order $s+2$ at $z$ forces the curvature of $\widetilde g_0$ and its covariant derivatives through order $s$ at $z$ to take values in $\hprescribed$. As $s$ is arbitrary, analyticity gives the inclusion of holonomy algebras (Section~\ref{sec:holonomyA}).
\end{proof}

\begin{cor}[Rank-one reductions]\label{rankone}
Suppose that $\hprescribed=\h+\mathfrak j(\hprescribed)$, $\h\subsetneq\hprescribed$ and the generic rank of $\hprescribed^1$ is one. Among the formal ambient normal forms preserving $\hprescribed$ on a common comparison domain, all have formal holonomy $\hprescribed$ with at most one exception. An exceptional normal form has formal holonomy $\h$; it exists locally at every $\h$-regular point.
\end{cor}
\begin{proof}
For every $\h\subseteq\mathfrak c\subsetneq\hprescribed$, the generic intersections $\mathfrak c^1$ must vanish. Otherwise they coincide generically with $\hprescribed^1$, so $\mathfrak c$ contains $\h+\mathfrak j(\hprescribed)=\hprescribed$. By the realisation criterion the only possible proper holonomy is thus $\h$. Here $\h^1$ has generic rank zero by the same argument. Two normal forms with that holonomy agree on the regular locus by Theorem~\ref{formalmain} and hence agree everywhere by continuity. Existence at an $\h$-regular point follows from Theorem~\ref{main}.
\end{proof}

\subsection{The flat model and enlargement ideals}
The flat ambient metric preserves every prescribed algebra. Thus $\hprescribed$ occurs generically precisely when $\hprescribed=\mathfrak j(\hprescribed)$. For a simple algebra it suffices that $\hprescribed_{[X]}^1\ne0$ generically. At every $\hprescribed$-regular point the realisation may agree to any prescribed finite order with the flat ambient metric.

For a parallel splitting into complementary maximal isotropic tractor bundles, write the model as $V=E\oplus F$ with $F\cong E^*$ via the metric. On the regular locus the canonical tractor $X=z+y$, $z\in E$, $y\in F$, has both components non-zero and $y(z)=0$. The common nilradical intersection of $\gl(E)$ and $\slie(E)$ is the line spanned by $y\wedge z$ (\cite[Lemma~2.10 and the subsequent discussion]{H26B}). Its associated tangent line governs the ambiguity, so on this locus the divergence equation is transport along that line. The nilradical intersection may have larger dimension at exceptional points. The tractor holonomy is contained in $\slie(E)$ by \cite[Corollary~3.6]{H26B}, and the enlargement criterion shows that $\gl(E)$ cannot occur as the formal ambient holonomy algebra. For incidence with one of the summands see Proposition~\ref{incidenceA}. In odd dimensions the non-resonant reconstruction precludes non-zero analytic ambient holonomy over the flat conformal model.

\begin{rema}[An exact enlargement over the flat conformal structure]\label{flatexample}
Let $g=2du\,dv+\sum dx_a^2$ and $g_\rho=g+\rho^mdu^2$. The slices are flat and $g_\rho^{-1}g_\rho'$ is trace-free with square zero. The only remaining Ricci equation is $\rho g_\rho''-(m-1)g_\rho'=0$, so the metric is exactly Ricci-flat. The critical change $du^2$ gives the connection coefficient $A_{m-1,u}=-\tfrac m2X\wedge Z(\partial_v)$ in the flat parallel tractor frame. The parallel flat tractors $Y$ and $uY+Z(\partial_v)$ span a fixed totally isotropic plane $U$. The image of the critical transverse curvature spans $\mathfrak j_U=\slie(U)\ltimes((U\otimes W)\oplus\Lambda^2U)$, $W=U^\perp/U$: generically $Z(\partial_v)$ spans $U\cap X^\perp$, and the wedges $X\wedge(U\cap X^\perp)$ span this ideal by varying the isotropic line. Thus reconstruction gives exact holonomy $\mathfrak j_U$.
\end{rema}

\begin{samepage}
Let $\mathcal C(V)=\{\mathfrak c\subseteq\g:\mathfrak j(\mathfrak c)=\mathfrak c\}$. The following formulation does not require a classification of this set. In Appendix~\ref{sec:classificationconsequences} we apply it to completely reducible ambient holonomy and to conformal structures of Lorentzian signature.
\begin{thm}[Realisation over the flat model and holonomy enlargements]\label{ambientclassification}
For a smooth obstruction-flat conformal structure of even dimension $n\ge4$, with the local holonomy comparison of Theorem~\ref{main}, the formal ambient holonomy algebras occurring locally on a dense open set are precisely
\[
 \hprescribed=\h+\mathfrak c,\qquad \mathfrak c\in\mathcal C(V),\qquad [\h,\mathfrak c]\subseteq\mathfrak c.
\]
Each such sum occurs at every $\hprescribed$-regular point, retaining any finite jet of an existing $\hprescribed$-preserving formal metric there. Conversely, realisation at even one point implies this form. For analytic data these statements hold for actual analytic metrics and their holonomy algebras. In particular on the flat conformal model each $\mathfrak c\in\mathcal C(V)$ in the appropriate even dimension occurs, retaining any finite jet of the flat ambient metric at a regular point.

Every algebra in the displayed family is a conformal Berger algebra, i.e. $\operatorname{Ber}_N(\hprescribed)=\hprescribed$ in the notation of \cite{H26B}. If $\hprescribed\ne\h$, then
\begin{equation}\label{strictrankgrowth}
 \rk_{\rm gen}\hprescribed^1>\rk_{\rm gen}\h^1.
\end{equation}
The last two conclusions hold for the indicated algebraic sums without the obstruction-flatness hypothesis; more generally the proof uses only $\h=\operatorname{Ber}_N(\h)$. Extension at singular points is governed by the conditions in Appendix~\ref{removabilityA}.
\end{thm}
\end{samepage}
\begin{proof}
The operation $\mathfrak j$ is monotone, idempotent and equivariant \cite[Proposition~2.7]{H26B}. By Theorem~\ref{main} a realised algebra is $\h+\mathfrak j(\hprescribed)$ and $\mathfrak j(\hprescribed)$ is a nilradical-generated ideal. Conversely, for $[\h,\mathfrak c]\subseteq\mathfrak c$ the sum $\h+\mathfrak c$ is a Lie algebra, and $\mathfrak c=\mathfrak j(\mathfrak c)\subseteq\mathfrak j(\h+\mathfrak c)$ by monotonicity. Thus the sum satisfies the realisation condition. Apply Theorem~\ref{main}; the flat case has $\h=0$.

By the smooth conformal Berger criterion of \cite[Theorem~B]{H26B}, $\h=\operatorname{Ber}_N(\h)$. The two generation maps satisfy $\mathfrak j(\mathfrak a)\subseteq\operatorname{Ber}_N(\mathfrak a)\subseteq\mathfrak a$ and are monotone. Hence for $\hprescribed=\h+\mathfrak c$,
\[
 \h\subseteq\operatorname{Ber}_N(\hprescribed),\qquad
 \mathfrak c=\mathfrak j(\mathfrak c)\subseteq\operatorname{Ber}_N(\hprescribed).
\]
Together these inclusions give the asserted Berger property. If the two generic ranks are equal, inclusion implies equality of the nilradical intersections on the common generic locus. Their spans are then equal, so $\mathfrak c\subseteq\mathfrak j(\hprescribed)=\mathfrak j(\h)\subseteq\h$, contrary to strictness. This proves \eqref{strictrankgrowth}.
\end{proof}

\begin{cor}[Strict rank-one enlargement]\label{rankoneobstructionA}
Suppose that a conformal structure of even dimension $n\ge4$ admits a prescribed holonomy reduction of generic rank one with $\hprescribed=\h+\mathfrak j(\hprescribed)$ and $\hprescribed\ne\h$. Then the source has generic rank zero and the Fefferman--Graham obstruction vanishes. The formal enlargement statement of Theorem~\ref{main} applies at the regular points for the prescribed algebra, and for analytic data so does the analytic statement.
\end{cor}
\begin{proof}
The rank argument in Theorem~\ref{ambientclassification} uses no ambient metric or obstruction hypothesis, and gives $\rk_{\rm gen}\h^1=0$. By \cite{LL17} the obstruction insertion has image in $\mathcal H^1$, hence is zero on a dense set and everywhere by continuity. Now apply Theorem~\ref{main}.
\end{proof}

\subsection{Pointwise realisation of infinitesimal holonomy}\label{sec:infinitesimalA}
At points where $\dim\mathfrak a_x$ drops, regularity for tractor holonomy alone need not suffice for the equality in Theorem~\ref{infequalityA} (Proposition~\ref{PWinfA}). There is nevertheless a pointwise analogue of \eqref{span}.

\begin{prop}[Infinitesimal holonomy enlargements]\label{infidealA}
For every smooth representative as above and every $z\in\mathcal G_x$ one has
\[
 \mathfrak b_z=\mathfrak a_x+\mathfrak j(\mathfrak b_z).
\]
Suppose $\h_{\mathrm{for}}=\h$. If the families $\mathfrak a_x\cap\mathfrak p_{\ell,+}$ and $\h\cap\mathfrak p_{\ell,+}$ have the same generic rank as $\ell$ varies, then $\mathfrak b_z=\mathfrak a_x$. This holds in particular if $\h^1$ has generic rank zero.
\end{prop}
\begin{proof}
Put $\mathfrak a=\mathfrak a_x$, $\mathfrak b=\mathfrak b_z$. As in the proof of \cite[Proposition~3.2]{H26B}, use a tractor frame obtained by parallel transport along coordinate rays from $x$ and take Taylor series in the coordinates $u$ at $x$. Put $S=\mathbb R[[u^1,\ldots,u^n]]$ and $K=\operatorname{Frac}S$. The tractor connection has coefficients in $\mathfrak a\otimes S$ by the radial curvature identity. By Section~\ref{sec:criticalA}, $\mathfrak b$ is generated by $\mathfrak a$ and the images of the Taylor coefficients of the critical curvature $R$.

For the formal canonical line $\ell$ we have
\[
 R\in\mathcal K_0(\mathfrak b_K),\qquad R(\mathfrak p_\ell)\subseteq\mathfrak a_K .
\]
Indeed, extend the curvature arguments by parallel transport along the transverse geodesics. The expressions $R(X,Z_i)$ and $R(Z_i,Z_j)$ use at most $m-2$ transverse entries. All tangential derivatives of these endomorphisms at the centre thus lie in $\mathfrak a$ by \cite[Theorem~1.1]{CGGH16}. Also $R(X,Y)=0$ by differentiating $\widetilde R(T,Y)=0$ along the geodesic, since $\widetilde\nabla_Y T=Y$. This proves the second inclusion, as the connection matrices are $\mathfrak a$-valued to all orders at $x$.

The canonical-line map has invertible differential at $x$, so its coordinates in an affine chart of the quadric are formal coordinates. Substitution therefore embeds the rational function field of the quadric into $K$. Thus the generic rank identities giving \eqref{relativecompletionA} hold at $\ell$ over $K$, and
\[
 R\in\mathcal K_0(\mathfrak a_K)+S^2_0(\mathfrak b_K\cap\mathfrak p_{\ell,+}).
\]
The second summand has image in $\mathfrak j(\mathfrak b)_K$ since a rational frame of the generic intersection takes values in $\mathfrak j(\mathfrak b)$ on a dense open set. Projecting modulo $\mathfrak a+\mathfrak j(\mathfrak b)$ and using $S\subset K$ shows that every Taylor coefficient of $R$ has image in this sum. Since $\mathfrak j(\mathfrak b)$ is an ideal of $\mathfrak b$, the sum is a Lie algebra, proving the formula.

Under the rank hypothesis $\mathfrak a\subseteq\mathfrak b\subseteq\h$ gives $\mathfrak a_\ell^1=\mathfrak b_\ell^1=\h_\ell^1$ on the common regular locus of the three algebras. Hence $\mathfrak j(\mathfrak b)\subseteq\mathfrak a$.
\end{proof}

The variation used in Proposition~\ref{jet} also allows us to prescribe infinitesimal holonomy at the centre.

\begin{thm}[Pointwise realisation of infinitesimal holonomy]\label{infrealisationA}
Let $x$ be a $\hprescribed$-regular point and $z\in\mathcal G_x$. Among the formal Ricci-flat ambient metrics preserving $\hprescribed\supseteq\h$, the largest infinitesimal holonomy algebra at $z$ and the largest formal holonomy algebra are respectively
\[
 \mathfrak a_x+\mathfrak j(\hprescribed)\qquad\text{and}\qquad
 \h+\mathfrak j(\hprescribed).
\]
Both are attained simultaneously, retaining any prescribed finite jet at $z$ of a given preserving formal metric. In particular full orthogonal infinitesimal ambient holonomy can be realised at every point of the cone with this finite-jet freedom.
\end{thm}
\begin{proof}
The upper bounds follow from Proposition~\ref{infidealA}, monotonicity of $\mathfrak j$ and Theorem~\ref{main}. Start with any preserving formal metric, which exists by Theorem~\ref{formalmain}. In rank zero both bounds are attained. Otherwise use the variation $R_\lambda=R_0+\lambda N$ of Proposition~\ref{jet}. By the proof of Proposition~\ref{infidealA} the images of the Taylor coefficients of $R_\lambda$ at $x$ belong to $\mathfrak b_z(\lambda)$. The corresponding images for $N$ span $\mathfrak j(\hprescribed)$ by the proof of Proposition~\ref{jet}. Applying the same determinant argument modulo $\mathfrak a_x$ gives $\mathfrak b_z(\lambda)=\mathfrak a_x+\mathfrak j(\hprescribed)$ except for finitely many $\lambda$. Since formal holonomy contains both $\h$ and $\mathfrak b_z(\lambda)$, it attains its upper bound for the same parameters. Finally $\mathfrak j(\g)=\g$ and every point is $\g$-regular.
\end{proof}

Thus a preserving formal metric with $\mathfrak b_z=\hprescribed$ exists at a $\hprescribed$-regular point precisely when $\hprescribed=\mathfrak a_x+\mathfrak j(\hprescribed)$. In this case equality persists over a neighbourhood of $x$, since finitely many curvature derivatives and their brackets spanning $\hprescribed$ at $z$ remain independent in a neighbourhood of $z$. Where $\mathfrak a_x=\h$ the criterion is just \eqref{span}.

\subsection{Restriction to a null hypersurface}
\begin{prop}[Restriction of Ricci-flat holonomy]\label{straightrestrictionA}
Let an analytic Ricci-flat metric of dimension $n+2$, $n\ge3$, admit a straight vector field $E$ and a non-empty connected open part of the null hypersurface of $E$ on which $E\ne0$. Let $\mathfrak b$ be the metric holonomy algebra and $\mathfrak a$ the holonomy algebra of the connection along the null hypersurface, compared in a common connected analytic neighbourhood. Then
\[
 \mathfrak b=\mathfrak a+\mathfrak j(\mathfrak b).
\]
If $n$ is odd, $\mathfrak b=\mathfrak a$. In all dimensions the restriction retains holonomy when $\mathfrak j(\mathfrak b)\subseteq\mathfrak a$.
\end{prop}
\begin{proof}
Straightness, $\widetilde\nabla E=\mathrm{id}$, gives
\[
 d(\widetilde g(E,E)/2)=E^\flat,\qquad
 \mathcal L_E\widetilde g=2\widetilde g,\qquad \widetilde R(E,\cdot)=0.
\]
Thus the tangent bundle of the null hypersurface is $E^\perp$ with radical $\mathbb RE$, and the local quotient by the flow of $E$ inherits a conformal structure. The flow and transverse null geodesics from a scale section give a straight ambient normal form. Along the cone the tangential Ricci equation reads
\[
 \Ric(g)-\tfrac{n-2}{2}g_1-\tfrac12\tr_g(g_1)g=0.
\]
Hence $g_1=2P$, so the restricted metric connection induces the normal tractor connection \cite{FG12,CGGH16}. Since $\widetilde R(E,\cdot)=0$, the dilation direction adds no local holonomy. We may therefore identify $\mathfrak a$ with the tractor holonomy on the quotient. In even dimension the Ricci-flat normal form has vanishing obstruction and Theorem~\ref{main} gives the assertion; in odd dimension Proposition~\ref{YMdevelopment} gives equality. Analytic continuation of the holonomy algebra gives the assertion on the connected comparison neighbourhood.
\end{proof}
The rank-zero restriction theorem of \cite[Proposition~4.4]{H26B} does not need Ricci-flatness for its first assertion. Gover and Leitner \cite[Theorem~6.4]{GL09} proved equality of conformal and ambient holonomy for certain products of Einstein manifolds.

\section{Canonical ambient metrics and curvature invariants}\label{sec:rigidity}
\subsection{The canonical metric on the regular locus}
For a reduction with generically trivial intersection with $\mathcal A^1$ there is no freedom in algebraic curvature completion or in the critical metric correction. The same intersection controls the obstruction tensor by \cite{LL17}. Thus a purely algebraic condition on a holonomy reduction gives a canonical ambient construction.

\begin{thm}[Canonical ambient metric]\label{canonical}
Suppose a parallel Lie subalgebra bundle $\Hprescribed\supseteq\mathcal H$ has generically trivial intersection with $\mathcal A^1$. In even dimension $n\ge4$ the conformal structure is obstruction-flat. On the $\hprescribed$-regular locus there is a unique formal ambient metric preserving the given reduction. Its formal holonomy algebra is $\h$. The metrics obtained from any two such reductions agree on their common regular locus (in common normal form). For analytic data Proposition~\ref{preserve} gives convergence and the resulting metric has holonomy algebra $\h$.

At an exceptional point it extends if and only if its unique critical correction extends in the given category (smooth or analytic). For analytic data the correction is represented in analytic trivialisations by quotients of real-analytic germs. Injectivity of the critical correction map at a point suffices for extension there. If $\hprescribed$ contains no non-zero rank-two nilpotent endomorphism, the metric exists locally at every point, formally in the smooth case and analytically for analytic data.

The construction is natural under local conformal isomorphisms of the reduced data. On its regular locus all ambient curvature derivatives are obtained from the tractor connection by tangential differentiation and algebraic curvature completion (Proposition~\ref{ambientcurvaturejets}). In particular they are finite-order differential constructions from the reduced data.
\end{thm}
\begin{proof}
By \cite[Theorem 1.1]{LL17}, $\im\mathcal O^\sharp\subseteq\D_{\mathcal H}\subseteq\D_{\Hprescribed}$, so $\mathcal O=0$ by density. Existence and uniqueness follow from Theorem~\ref{formalmain}, and equality of formal holonomy from Theorem~\ref{reconstruct} and \eqref{rigiditysymmetry}. Analyticity gives equality of the holonomy algebras. Since $\mathcal H\subseteq\Hprescribed$, a $\hprescribed$-regular point is also $\h$-regular in this case. The metric preserving $\mathcal H$ therefore agrees with that of each prescribed reduction of generic rank zero on the regular locus of the latter. Naturality follows from uniqueness. On a fixed comparison domain the metric on the regular locus of $\mathcal H$ depends only on the conformal structure. When passing to a smaller domain one must distinguish restriction of the given reduction from recomputing actual smooth holonomy. Wherever both rank-zero constructions are defined they agree: a metric preserving the smaller holonomy algebra also preserves the restriction of the larger one, and uniqueness applies there. The finite-order constructions below use the given holonomy reduction as part of the data, not a finite jet determining the local holonomy.

To study extension at an exceptional point, choose a local admissible reference in a fixed scale. On the regular locus the equation $J(S)=a$ has a unique solution. In the analytic case inverting a maximal non-zero minor expresses the solution by quotients of real-analytic functions, independent of the minor by uniqueness. If the solution extends, both its curvature equation and $\Div S=0$ extend by density. Formal reconstruction then gives the unique formal extension; in the analytic category the convergence argument in Appendix~\ref{analyticconvergence} applies also at the exceptional point. Conversely every extension has this correction on the regular locus. Changing the reference adds an admissible regular tensor to the correction; changing scale acts by the affine normal-form identification. Thus removability is independent of both choices.

If $J$ is injective at a point, it remains injective in a neighbourhood of that point. Its image is a subbundle containing the right hand side by density. Thus the unique solution extends and is divergence-free by density. By the arbitrary-line kernel identity, this injectivity is equivalent to the vanishing of the trace-free part of $S^2\hprescribed_{[X]}^1$; it holds also for a one-dimensional non-null intersection in the orthogonal quotient.

Every non-zero element of $\mathfrak p_{[X],+}$ is nilpotent of rank two. Conversely, a rank-two skew endomorphism is a decomposable bivector, nilpotent precisely when its image plane is degenerate. Choosing $X$ in the radical gives $X\wedge w$, $w\perp X$. Thus $\hprescribed$ contains no non-zero rank-two nilpotent endomorphism if and only if $\hprescribed_{[X]}^1=0$ for every isotropic line. In this case every point is regular.

On the rank-zero completion locus one can describe the unique supported curvature algebraically without selecting a complementary correction. The projection $\mathfrak p_{[X]}\to\hprescribed^*$ by the trace pairing is onto because $\hprescribed_{[X]}^1=0$. The curvature pairing on $\mathfrak p_{[X]}\times\mathfrak p_{[X]}$ descends to a symmetric form on $\hprescribed^*$ by the completion theorem: its kernel contains the kernel of this projection, since the complementary tensor is supported on $\mathfrak p_{[X],+}$. This determines the supported curvature uniquely. It is the differential extension argument, rather than this algebraic observation alone, that produces the canonical metric.

The assertion on curvature derivatives follows from Proposition~\ref{ambientcurvaturejets} below.
\end{proof}

The obstruction image inclusion gives $\rk\mathcal O\le\rk_{\rm gen}\h^1$ everywhere, by density. The obstruction-generated ideal is studied in \cite[Theorem~C]{H26B}. These are statements about conformal holonomy; when the obstruction is non-zero there is no Ricci-flat formal ambient metric.

\subsection{Canonical curvature and its derivatives}
The curvature of the canonical formal metric along the cone is the canonical algebraic completion $H_\hprescribed$ of the tractor curvature. Indeed it has image in $\hprescribed$, vanishes on $X\wedge V$ by straightness and restricts to the normal tractor curvature. By \cite[Corollary~3.1]{H26B} these conditions determine it uniquely on the locus where the rank is zero. It has weight $-2$; for $n>4$ it gives the usual curvature tractor $\mathbb W=(n-4)H_\hprescribed$ in the normalisation of \cite{GP06}. In dimension four the ambient obstruction tensor is a non-zero multiple of the Bach tensor, and $\mathbb W$ consists only of the Bach term in \cite[Eq.~(28)]{GP06}. Thus obstruction-flatness implies $\mathbb W=0$, whereas $H_\hprescribed$ need not vanish. By the canonical curvature operator result in \cite{H26B}, $H_\hprescribed$ vanishes precisely where the normal tractor curvature vanishes on the regular locus. In higher even dimensions, extension of the curvature along the cone does not suffice in itself for extension of the formal metric, since the critical transverse curvature derivative may fail to extend. The same algebraic lifting problem determines every higher curvature derivative, without choosing ambient transverse coordinates.

\begin{prop}[Covariant derivatives of the canonical ambient curvature]\label{ambientcurvaturejets}
Under the hypotheses of Theorem~\ref{canonical}, all the weighted curvature jets of the preserving formal metric on the regular locus,
\[
 H^{(j)}=\left.\widetilde\nabla^j\widetilde R\right|_{\mathcal G},\qquad j\ge0,
\]
are determined recursively by $H^{(0)}=H_\hprescribed$, tangential tractor differentiation and pointwise linear algebra relative to $\hprescribed$. In covariant tractor indices their weights are $-2-j$. Each is natural for the reduced conformal structure and involves only finitely many derivatives of its data.
\end{prop}
\begin{proof}
Existence follows from the formal extension theorem. Suppose the tensors through order $j-1$ have been determined, $j\ge1$. Tangential tractor differentiation determines $H^{(j)}$ when its first derivative argument lies in $X^\perp$ (in the Euler direction one uses homogeneity). By covariant derivative commutation, which involves only lower jets, this determines $H^{(j)}$ whenever any derivative argument lies in $X^\perp$.

Choose a transverse tractor $Y$ with $(X,Y)=1$. It remains to determine the curvature operator
\[
 B_j=H^{(j)}(Y,\ldots,Y;\cdot,\cdot)\in\mathcal K_0(\hprescribed)
\]
in the chosen scale. For $u,v\in X^\perp$, differentiation of the second Bianchi identity gives
\begin{align*}
 B_j(u,v)={}&-H^{(j)}(Y,\ldots,Y,u;v,Y)\\
 &-H^{(j)}(Y,\ldots,Y,v;Y,u),
\end{align*}
where each term on the right has $j-1$ initial derivative arguments $Y$. By straightness, differentiation of $\widetilde R(T,v)=0$ gives
\[
 B_j(X,v)=-jH^{(j-1)}(Y,\ldots,Y;Y,v),\qquad v\in V.
\]
Indeed $\widetilde\nabla T=\mathrm{id}$ and $\widetilde\nabla^2 T=0$. Thus $B_j$ is known on $\Lambda^2 X^\perp+X\wedge V=\mathfrak p_{[X]}$. It is uniquely determined by the restriction map
\[
 \operatorname{res}_{[X]}:\mathcal K_0(\hprescribed)
 \longrightarrow\operatorname{Hom}(\mathfrak p_{[X]},\hprescribed),
\]
whose kernel is $S^2_0\hprescribed_{[X]}^1$ by \cite[Theorem~A]{H26B}. The kernel is zero by hypothesis. Thus the transverse prolongation of curvature is the same algebraic lifting problem at each order. Its right hand side is determined by tangential differentiation, the Bianchi identity and straightness, and belongs to the image by existence of the formal metric. The injective restriction map has a local smooth (respectively analytic) left inverse, obtained by choosing a non-zero maximal minor. This proves recursive determination from finite jets of the reduced data. Under a dilation the covariant tensor $\widetilde\nabla^j\widetilde R$ has homogeneity two, and each of its $4+j$ tractor inputs has degree $-1$. This gives weight $-2-j$. Uniqueness makes the construction independent of the transverse tractor and scale.
\end{proof}

Without the rank-zero assumption the homogeneous pointwise reconstruction equations just used have solutions of the form $(X^\flat)^{\otimes j}\otimes R$, with $R\in S^2_0\hprescribed_{[X]}^1$. Indeed the tensor is symmetric in its homogeneous derivative arguments and vanishes on $X^\perp$, and the remaining curvature operator vanishes on $\mathfrak p_{[X]}$. Conversely these tensors satisfy the homogeneous identities: the curvature components are supported in $X\wedge X^\perp$ and the differentiated second Bianchi identity follows by alternation with $X^\flat$. Intrinsically, after using the tractor metric to identify dual tractor factors, this kernel is $(\mathcal L^{\otimes j}\otimes S^2_0\Hprescribed^1)[-2-j]$ on the regular locus. It describes the freedom in the pointwise linear equations with fixed lower jets, not the freedom to prescribe actual ambient jets independently of the Ricci equations.

For example, the full second Bianchi identity and Ricci-flatness give $H^{(1)}_{[ABC]DE}=0$ and $(H^{(1)})^A{}_{ABCD}=0$. Straightness and homogeneity give $H^{(1)}_{EABCD}X^A=-H_{EBCD}$ and $X^EH^{(1)}_{EABCD}=-2H_{ABCD}$. Thus on the regular locus the transverse derivative is determined by curvature completion even at exceptional weights of the usual tractor differential calculus (cf.\ \cite{GP03,GP06}). Contractions of these reconstructed tensors furnish relative conformal invariants to arbitrary order. Their naturality is relative to the reduction; universality as polynomial invariants of the conformal metric alone is a separate question.

\subsection{Geometric instances of rigidity}
\paragraph{Determining tractors.}
For a parallel tensor tractor $\chi$ with parallel infinitesimal stabiliser bundle $\Hprescribed_\chi$ of model algebra $\hprescribed_\chi$, the kernel of Graham--Willse's map $F_\chi(w)=(X\wedge Z(w))\cdot\chi$ is $\D_{\Hprescribed_\chi}$ (using a scale to identify vectors and covectors). Their determining condition \cite[Definition 4.1]{GW12} is injectivity on smooth sections, hence generic rank zero in the analytic setting. Since $\h\subseteq\hprescribed_\chi$, Theorem~\ref{canonical} gives existence on the $\h$-regular locus and simultaneous parallel extension of all tractors. On the $\hprescribed_\chi$-regular locus the metric is also the unique formal Ricci-flat ambient normal form extending $\chi$, with analytic uniqueness for analytic data, by Proposition~\ref{preserve} (or \cite[Proposition 4.2]{GW12}). For a tuple of parallel tractors use its common infinitesimal stabiliser $\bigcap_i\hprescribed_{\chi_i}$. Its associated distribution is the intersection of the individual distributions, so simultaneous preservation can be rigid even when individual preservation is not. Apply Theorem~\ref{formalmain} at points regular for this common stabiliser algebra.

\paragraph{Reductions of constant rank zero.}
A parallel orthogonal tractor hypercomplex triple forces obstruction-flatness and determines a unique formal ambient metric preserving the triple in a neighbourhood of each point. Indeed, quaternionic-linear endomorphisms have real rank divisible by four. The canonical formal metric carries the parallel triple and has formal holonomy equal to conformal holonomy. For analytic data it is hyperk\"ahler and has holonomy algebra equal to the tractor holonomy algebra. This applies in particular to quaternionic-contact Fefferman structures with this parallel triple \cite{Alt10}. The same rank argument applies to a parallel self-adjoint complex structure on the tractor bundle, since complex-skew endomorphisms for the induced complex symmetric form have even complex rank. Lie algebras represented by the infinitesimal action of compact subgroups also contain no non-zero nilpotent endomorphisms.

\paragraph{Irreducible holonomy.}
In even dimension the irreducible conformal holonomy algebras of generic rank zero are
\[
 \mathfrak{sp}(r,s),\qquad \so(k,\C)_{\mathbb R},\qquad
 (\mathfrak g_2^{\C})_{\mathbb R},\qquad \mathfrak{spin}(7,\C)_{\mathbb R}
\]
in the real metric representations of \cite[Theorem~D]{H26B}. Their rank is zero everywhere. Hence Theorem~\ref{canonical} gives the canonical formal metric at every point and convergence for analytic structures. For the other completely reducible rank-zero representations the same conclusion holds on the regular locus.

For example, let $dr^2+r^2h$ be a real-analytic Riemannian Ricci-flat cone of dimension $k\ge3$. The construction in the proof of \cite[Theorem~D]{H26B} gives
\[
 \widetilde g=\operatorname{Re}(dz^2+z^2h^\C),\qquad
 g=-\operatorname{Im}h^\C\quad\text{on the section }z=e^{i\pi/4}.
\]
The real part of the holomorphic metric is Ricci-flat and its straight field is the real radial field. The metric holonomy consists of complex-skew endomorphisms, whose real ranks are divisible by four. Proposition~\ref{straightrestrictionA} therefore gives equality with the tractor holonomy of $[g]$, and Theorem~\ref{canonical} identifies $\widetilde g$ as its canonical ambient metric. This argument also applies when the complexified representation is reducible.

\begin{cor}[Ambient holonomy in definite signature]\label{definite}
\definiteholonomystatement

At an exceptional point $\g$ still occurs, and $\h$ occurs precisely when the canonical critical correction is removable.
\end{cor}
\begin{proof}
For any proper $\hprescribed\subset\g$, \cite[Theorem~A]{H26B} makes $\hprescribed_{[X]}^1$ generically totally isotropic in a definite orthogonal quotient, hence zero. Applied to $\h$ this gives obstruction-flatness and uniqueness of the holonomy-preserving normal form on the regular locus by Theorem~\ref{canonical}. If $\hprescribed$ occurs as ambient holonomy and is proper, then $\mathfrak j(\hprescribed)=0$ and Theorem~\ref{main} gives $\hprescribed=\h$. The assertion on removability follows from Theorem~\ref{canonical}.

For obstruction-flat data Theorem~\ref{main} gives full orthogonal holonomy at every point. This also covers the case $\h=\g$, in which no other holonomy is possible. Applying Proposition~\ref{jet} with $\hprescribed=\g$ to the canonical metric gives the assertion on finite jets.
\end{proof}

The regularity assumption is essential. In the almost Einstein examples of Appendix~\ref{app:almostEinstein} the critical coefficient of the canonical metric has a simple pole along the zero set of the scale. There every analytic Ricci-flat ambient metric has full orthogonal holonomy.

\section{Geometric realisations of ambient holonomy}\label{sec:geometricapplications}
We first illustrate the parametrisation in Theorem~\ref{formalmain} for reductions of positive rank. We then return to the question of simultaneous extension. In our final example, of signature $(3,3)$, we can prescribe exactly which parallel spin tractors extend while keeping any finite jet of the canonical ambient metric fixed at a point.

\subsection{CR Fefferman spaces}\label{feffermanA}
Consider an analytic Levi non-degenerate integrable CR manifold and its Fefferman conformal structure. For the twistor spinors of Lorentzian Fefferman spaces see \cite{Bau99}. The parallel orthogonal tractor complex structure $I$ of \cite{CG08} determines the unitary reduction. For integrable CR structures the normal tractor connection also preserves a complex volume form locally, so the normal tractor holonomy lies in the special unitary algebra $\hprescribed=\mathfrak{su}(a,b)$, $a+b=m+1$ (see also \cite{CG10} for the holonomy characterisation and \cite{Leit08} for the reduction from unitary to special unitary holonomy). The projection of $I$ to $\mathcal A/\mathcal A^0\cong TM$ is the conformal Killing field $v$ generating the vertical distribution. If a non-zero $X\wedge w$ commutes with $I$, its image plane is $I$-invariant, hence is $\langle X,IX\rangle$. Conversely $X\wedge IX$ commutes with $I$ and has zero complex trace. Thus the unitary and special unitary intersections coincide:
\[
 (\mathfrak u(a,b))_{[X]}^1=\hprescribed_{[X]}^1=\langle X\wedge IX\rangle,\qquad \D_{\Hprescribed}=\langle v\rangle.
\]
Here the symmetric second fundamental form vanishes already by the null Killing property of $v$. The CR obstruction vanishes precisely when the conformal obstruction vanishes (see \cite[Section~3]{GH08} and \cite[Section~4]{GW12}). In a Fefferman scale $v$ is null and Killing, so $\Div v=0$ and $D_vv=0$. In particular
\[
 \Div(fv\otimes v)=v(f)v.
\]
Suppose now that the CR obstruction vanishes. By Proposition~\ref{preserve} the analytic normal forms extending the complex structure are parametrised, relative to one such normal form, by one analytic function on the local CR quotient. Preservation of $I$ gives a pseudo-K\"ahler metric; Ricci-flatness reduces its holonomy algebra to the special unitary algebra. Since $\mathfrak j(\hprescribed)=\hprescribed$, on a fixed local comparison patch all these metrics have full special unitary holonomy with at most one exception by Corollary~\ref{rankone} (and by containment if $\h=\hprescribed$). If $\h\subsetneq\hprescribed$, the exceptional metric exists at every $\h$-regular point and has holonomy $\h$.

For a CR hyperquadric the Fefferman conformal structure is flat. With the flat ambient metric as origin, every non-zero analytic ambiguity in this family has full special unitary holonomy. This follows from Corollary~\ref{rankone}; the flat metric is the unique exception.

\paragraph{Comparison with the CR ambient construction.}
The scalar freedom agrees with that of the classical complex ambient construction \cite{Fef76,Gra87,GW12}. In homogeneous complex coordinates its K\"ahler potential is $q=\widetilde g(X,X)/2$. Straightness gives $dq=\widetilde g(X,\cdot)$ and, with $d^cq=-dq\circ I$, one has $d^cq=\widetilde g(IX,\cdot)$ and $\widetilde g(U,V)=\tfrac12dd^cq(U,IV)$. A change of classical CR ambiguity has the form
\[
 q'-q=\alpha q^{m+2}+O(q^{m+3}),
\]
where $\alpha$ is circle-invariant and has the requisite homogeneity. At leading order the change of the metric is
\[
 \tfrac{(m+1)(m+2)}2\alpha q^m\big((dq)^2+(d^cq)^2\big).
\]
On cone-tangent vectors $dq=0$. Since $q=t^2\rho$ in normal form and the restriction of $d^cq$ to the scale section is $v^\flat$, we obtain
\begin{equation}\label{crambiguityA}
 g'_m-g_m=\tfrac{(m+1)(m+2)}2\alpha|_{t=1,\rho=0}\,v^\flat\otimes v^\flat.
\end{equation}
The two transverse geodesic identifications differ by $O(\rho^{m+1})$ in common complex coordinates (the metric and connection differences start at orders $m$ and $m-1$), so the coefficient on cone-tangent vectors is unchanged. For the convention of \cite{GW12}, $q=-|z^0|^2u/2$ and $u'-u=A u^{m+2}+O(u^{m+3})$; on $|z^0|=1$ the parameter is $\alpha=(-2)^{m+1}A$.

The classical formal Ricci-flat K\"ahler family for obstruction-flat CR data therefore has precisely the preserving affine parameters above. For analytic data and analytic parameters, normal-form convergence and uniqueness identify the families as analytic germs up to the normal-form identification. In particular the comparison of the parameters uses the scalar ambiguity of the classical construction and does not require the classification of the realisable holonomy algebras.

\subsection{Bryant distributions}\label{bryantA}
For Bryant's generic three-plane distribution $\D$ on a six-manifold \cite{Bry06}, the reduction to $\hprescribed=\mathfrak{spin}(4,3)$ is given by a non-null parallel tractor half-spinor $\psi$. Its underlying twistor spinor $\chi$ has annihilator $\D$ \cite{HS11}. The condition $(X\wedge Z(w))\cdot\psi=0$ is precisely $w\cdot\chi=0$, so $\D_{\Hprescribed}=\D$. Here the distribution is non-integrable. Proposition~\ref{movinggeodesic} gives its vanishing symmetric second fundamental form, so the divergence of a symmetric tensor in this distribution again takes values in it. In the analytic obstruction-flat case Proposition~\ref{preserve} parametrises all preserving normal forms by three functions of six variables and three Cauchy data of five variables. Since $\mathfrak j(\hprescribed)=\hprescribed$, Proposition~\ref{jet} gives full split spin holonomy with any prescribed finite jet of a preserving metric. In particular even the flat Bryant distribution admits Ricci-flat ambient metrics of full split spin holonomy agreeing with the flat ambient metric to any prescribed finite order at a point. Anderson, Leistner and Nurowski \cite[Corollary~5.1]{ALN20} exclude full split spin holonomy for the explicit family of ambient metrics given by their formula~(5.22).

There is a direct spinorial explanation of the divergence identity. Write the twistor equation as $D_u\chi=u\cdot\eta$. For $u,w\in\Gamma(\D)$ differentiation of $w\cdot\chi=0$ gives
\[
 (D_u w+D_w u)\cdot\chi=-(w\cdot u+u\cdot w)\cdot\eta=0.
\]
Thus the transverse second fundamental form is alternating, and contracting it with any symmetric tensor in $S^2\D$ gives zero. This also explains why non-integrability is not an impediment to the divergence equation. For a Bryant distribution whose obstruction tensor has rank three see \cite[p.~433]{LL17} and the proof of \cite[Theorem~D]{H26B}.

\subsection{Parallel totally isotropic tractor subbundles}
Let $\mathcal U\subset\T$ be a parallel totally isotropic subbundle of rank $k\ge2$ with fibre $U\subset V$. The filtration $U\subset U^\perp\subset V$ determines the ideal
\[
 \mathfrak j_U=\ker\big(\mathfrak p_U\longrightarrow\mathbb R\oplus\so(W)\big),
 \qquad W=U^\perp/U,
\]
where the map is the trace of the action on $U$ together with the induced action on $W$. In a Witt splitting this ideal is $\slie(U)\ltimes\mathfrak p_{U,+}$; the nilradical has canonical subspace $\Lambda^2U$ and quotient $U\otimes W$. By \cite[Lemma~2.10]{H26B}, on the locus $(X,U)\ne0$,
\[
 (\mathfrak p_U)_{[X]}^1=(\mathfrak j_U)_{[X]}^1=X\wedge(U\cap X^\perp),
 \qquad \mathfrak j(\mathfrak p_U)=\mathfrak j(\mathfrak j_U)=\mathfrak j_U.
\]
In particular the associated tangent distribution is the image of $\mathcal U\cap X^\perp$ in $X^\perp/\langle X\rangle$ (with the usual density identification), of generic rank $k-1$. For the local description in terms of Walker metrics see Lischewski \cite[Theorem~1]{Lis15}.

\begin{cor}\label{nullplaneA}
Let $(M,c)$ be analytic and obstruction-flat of even dimension $n\ge4$ with a parallel totally isotropic tractor subbundle $\mathcal U$ of rank $k\ge2$ with fibre $U$. The algebra $\hprescribed=\h+\mathfrak j_U$ occurs as ambient holonomy at every $\hprescribed$-regular point, in particular on the locus $(X,\mathcal U)\ne0$, retaining any prescribed finite jet of an existing metric preserving $\hprescribed$. At every $\hprescribed$-regular point the preserving family is parametrised locally by $(k-1)(k-2)/2$ arbitrary analytic functions of $n$ variables and $k-1$ analytic functions of $n-1$ variables, after the choices in Theorem~\ref{formalmain}. In the smooth obstruction-flat case the corresponding statements hold for formal metrics and formal holonomy with smooth functions.
\end{cor}
\begin{proof}
Since $\mathfrak j_U\subseteq\hprescribed\subseteq\mathfrak p_U$, the displayed identities give $\mathfrak j(\hprescribed)=\mathfrak j_U$ and generic rank $k-1$. Apply Theorems~\ref{main} and \ref{formalmain} and Proposition~\ref{preserve}.
\end{proof}
By Theorem~\ref{main} the preserving families for the plane stabiliser and for $\h+\mathfrak j_U$ coincide, and the latter is the largest generically occurring holonomy inside the stabiliser. Over the flat model this gives holonomy $\mathfrak j_U$ for each such rank and signature. For reductions preserving a totally isotropic plane of higher dimension, obstruction-flatness remains a hypothesis.

\paragraph{Conformal pure radiation with parallel rays.}
On the locus $(X,\mathcal U)\ne0$ a parallel totally isotropic tractor two-plane $\mathcal U$ is equivalent to the conformal pure radiation condition with parallel rays \cite{LN12b}. In a pure radiation scale the parallel null line distribution is the image of $\mathcal U\cap X^\perp$ in the orthogonal quotient of the canonical line. Put $\hprescribed=\h+\mathfrak j_U$ as above. Take a recurrent generator $v$ of this line, so $D v=\alpha\otimes v$. For an analytic obstruction-flat structure the raised differences of the critical coefficients of plane-preserving ambient metrics are of the form $fv\otimes v$. Since $\Div v=\alpha(v)$ and $D_vv=\alpha(v)v$, the divergence condition becomes
\[
 \Div(fv\otimes v)=\big(v(f)+2\alpha(v)f\big)v=0.
\]
After rescaling $v$ to be affine along its rays, $v(f)=0$. Thus the entire preserving analytic family is parametrised, relative to a reference metric, by one arbitrary analytic function on a local transverse hypersurface. If $\hprescribed$ strictly contains $\h$, Corollary~\ref{rankone} shows that all members have holonomy $\hprescribed$ with at most one exception. The exceptional metric has holonomy $\h$ and exists locally at points which are also $\h$-regular. If $\hprescribed=\h$, every member has this holonomy.

For a strict enlargement, obstruction-flatness is automatic by Corollary~\ref{rankoneobstructionA}. The flat example of Remark~\ref{flatexample} belongs to the pp-wave ambient metrics of \cite{LN10}. The explicit constructions for pp-waves and conformal Walker metrics \cite{LN10,ALN20,ALLN24} give particular ambient metrics preserving the reduction. Here the divergence equation parametrises the complete preserving family for analytic obstruction-flat conformal pure radiation structures on the indicated locus and Corollary~\ref{rankone} determines its possible holonomies.

\subsection{Enlargements of hyperk\"ahler holonomy}\label{sec:spinexample}
For $r,s\ge1$ the analytic Ricci-flat metric of \cite[Proposition~A.2]{H26B} has holonomy $\mathfrak{sp}(r,s)$ and a straight vector field with regular null hypersurface. By Proposition~\ref{straightrestrictionA} the conformal quotient of signature $(4r-1,4s-1)$ has the same holonomy, since quaternionic-linear endomorphisms have real rank divisible by four. The metric is thus the canonical ambient metric of Theorem~\ref{canonical}. Choose a parallel orthogonal complex structure from the hyperk\"ahler triple. The corresponding special unitary algebra has rank one everywhere and is generated by its nilradical intersections, as in Section~\ref{feffermanA}. Proposition~\ref{jet} therefore gives the chain
\[
 \mathfrak{sp}(r,s)\subset\mathfrak{su}(2r,2s)\subset\so(4r,4s)
\]
with agreement to any prescribed finite order at a common cone point. The respective generic ranks are $0,1,n$. For $r=s=1$ there is a further intermediate algebra. All the choices can then be described in terms of parallel spin tractors.

\ifdim\dimexpr\pagegoal-\pagetotal\relax<26\baselineskip\newpage\fi
\begin{prop}[Prescribing the extension of parallel spin tractors]\label{fourholA}
There exists a non-flat real-analytic conformal structure of signature $(3,3)$ with a three-dimensional space $W$ of parallel spin tractors. For every subspace $S\subseteq W$ there is a real-analytic Ricci-flat ambient metric for which precisely the spin tractors in $S$ extend to parallel ambient spinors. Its holonomy algebra is the pointwise stabiliser of $S$. For $\dim S=3,2,1,0$ these algebras are
\[
 \mathfrak{sp}(1,1),\qquad \mathfrak{su}(2,2),\qquad \mathfrak{spin}(4,3),\qquad \so(4,4),
\]
respectively. At any given cone point the metrics may agree with the canonical hyperk\"ahler ambient metric to any prescribed finite order.
\end{prop}

\begin{proof}
Take $r=s=1$ above. The conformal quotient is non-flat since its tractor holonomy is $\mathfrak{sp}(1,1)$. Its fixed spinors form a definite three-dimensional space $W$ of one chirality. For any flag $0\subset L\subset W_2\subset W$ the pointwise stabilisers of $W,W_2,L,0$ are the four algebras displayed above (see the spin representation calculation in Appendix~\ref{app:irreducible}).

Choose such a flag containing $S$. The canonical metric preserves all four reductions. The three larger algebras have constant positive rank and each is generated by its nilradical intersections (Sections~\ref{feffermanA} and~\ref{bryantA} for the two proper ones). Proposition~\ref{jet} therefore realises the pointwise stabiliser of $S$ with the prescribed jet.

A parallel spin tractor extends locally precisely when its value is fixed by ambient holonomy. In the half-spin module $\Delta$ containing $W$ we have $\Delta=S\oplus S^\perp$ since $W$ is definite. By triality the pointwise stabiliser of $S$ acts on $S^\perp$ as its full orthogonal Lie algebra. Since $\dim S^\perp\ge5$, the fixed space is exactly $S$. There are no parallel spin tractors of the opposite chirality.
\end{proof}
\begin{center}
\begin{tikzpicture}[x=1cm,y=1cm,every node/.style={font=\small},
 guide/.style={black!55,thin}]
 \fill[black!3] (0,0) circle (1.15);
 \draw[black!50] (0,0) circle (1.15);
 \fill[blue!9] (0,0) ellipse (1.15 and .40);
 \draw[blue!65!black,densely dashed] (1.15,0) arc[start angle=0,end angle=180,x radius=1.15,y radius=.40];
 \draw[blue!65!black] (-1.15,0) arc[start angle=180,end angle=360,x radius=1.15,y radius=.40];
 \draw[teal!70!black,very thick] ({-1.15/sqrt(2)},{-.40/sqrt(2)})--({1.15/sqrt(2)},{.40/sqrt(2)});
 \fill (0,0) circle (1.3pt);
 \draw[guide] (.72,.90)--(1.65,.90)--(2.10,.90);
 \draw[guide] (1.10,-.12)--(1.65,.30)--(2.10,.30);
 \draw[guide] (.65,.226)--(1.45,-.30)--(2.10,-.30);
 \draw[guide] (0,0)--(0,-.90)--(2.10,-.90);
 \node[anchor=west] at (2.18,.90) {$W$};
 \node[anchor=west] at (2.18,.30) {$W_2$};
 \node[anchor=west] at (2.18,-.30) {$L$};
 \node[anchor=west] at (2.18,-.90) {$0$};
 \node[anchor=west] at (3.00,.90) {$\mathfrak{sp}(1,1)$};
 \node[anchor=west] at (3.00,.30) {$\mathfrak{su}(2,2)$};
 \node[anchor=west] at (3.00,-.30) {$\mathfrak{spin}(4,3)$};
 \node[anchor=west] at (3.00,-.90) {$\so(4,4)$};
 \node[anchor=west,font=\scriptsize\itshape] at (3.00,1.35) {Pointwise stabiliser};
 \node[font=\small] at (0,-1.45) {$0\subset L\subset W_2\subset W$};
\end{tikzpicture}
\end{center}

Thus no finite jet of the canonical metric at a cone point determines which parallel spin tractors extend. By Theorem~\ref{reconstruct} the tractor connection and the critical transverse curvature along an open cone patch determine the subspace $S$ completely.

\clearpage
\appendix
\section{The divergence equation and analytic convergence}\label{app:analysis}
\subsection{The full divergence equation}\label{app:divergence}
The symbol of divergence $\mathsf D$ on trace-free symmetric two-tensors is surjective at every real non-zero covector: failure of surjectivity would require a non-zero symmetrised product of that covector with another covector to be a multiple of the non-degenerate metric, impossible in dimension $n\ge3$ by rank. For analytic data a splitting at a non-zero conormal gives local solvability by Cauchy--Kowalevski. 

For smooth data choose positive-definite auxiliary bundle metrics and a density. The operator $\mathsf D\mathsf D^*$ is elliptic. On a sufficiently small coordinate ball the Dirichlet form $\|\mathsf D^*u\|_2^2$ is coercive on $H^1_0$: freezing the principal symbol of $\mathsf D^*$ gives the estimate $\|\nabla u\|_2\le C\|\mathsf D^*_{\rm principal}(x_0,\partial)u\|_2$ by Fourier transformation of zero extensions; coefficient variation and the lower order term are absorbed by shrinking the ball and Poincar\'e's inequality. Solve $\mathsf D\mathsf D^*u=f$ weakly with zero Dirichlet data. Interior elliptic regularity gives a smooth solution for smooth $f$, and $S=\mathsf D^*u$ solves $\mathsf D S=f$. Thus an admissible formal reference metric always exists locally when the obstruction vanishes.

For the full orthogonal algebra in Proposition~\ref{jet} we need the following refinement.

\begin{lem}[Smooth realisation of finite jets]\label{app:jets}
Let $g$ be a smooth pseudo-Riemannian metric of dimension $n\ge3$ and $L\ge1$. Every $L$-jet at $x$ of a trace-free symmetric two-tensor satisfying the divergence equation $\Div T=0$ through order $L-1$ is realised by a smooth local solution. In particular one may choose a solution whose first non-zero homogeneous term at $x$ has degree $L$ and is invertible in some direction.
\end{lem}
\begin{proof}
Trivialise the bundle of trace-free symmetric contravariant tensors and the target bundle in coordinates $q$ centred at $x$. Write the divergence operator as $A^i(q)\partial_i+B(q)$. Under $q=\delta y$ the homogeneous equation becomes $D_\delta T=0$ on the unit ball, where
\[
 D_\delta=A^i(\delta y)\partial_{y_i}+\delta B(\delta y),\qquad
 D_0=A^i(0)\partial_{y_i}.
\]
Let $E_\delta$ be the space of $L$-jets $P$ at zero satisfying $j_0^{L-1}(D_\delta P)=0$. At $\delta=0$ the space $E_0$ consists of the polynomials of degree at most $L$ annihilated by $D_0$. For a basis $P_i$ of this space solve
\[
 D_\delta D_\delta^*u_i=D_\delta P_i,\qquad u_i|_{\partial B_1}=0
\]
using auxiliary Euclidean inner products. As above, the adjoint symbol is uniformly injective on the unit sphere. Coercivity at $\delta=0$ persists for small $\delta$. Since $D_\delta P_i\to0$ smoothly, the energy bound and interior elliptic estimates give $D_\delta^*u_i\to0$ in $C^L$ on the half ball. The $L$-jets of the solutions $P_i-D_\delta^*u_i$ are therefore linearly independent. They span $E_\delta$ since the defining matrix varies continuously and hence $\dim E_\delta\le\dim E_0$ for small $\delta$. Undoing the dilation proves the jet assertion.

Choose a pseudo-orthonormal coordinate basis $e_j$ at $x$ with signs $\epsilon_j$. For $j<n$ take $i(j)\notin\{j,n\}$. The polynomial
\[
 P(y)=\sum_{j=1}^{n-1}y_{i(j)}^L
 \big(\epsilon_j e_j^{\otimes2}-\epsilon_n e_n^{\otimes2}\big)
\]
is trace-free for the metric at $x$, is annihilated by $D_0$ and is invertible when all $y_i$ are equal and non-zero. Its jet belongs to $E_\delta$ since $(D_\delta-D_0)P$ vanishes to order at least $L$. Realising this jet and undoing the dilation gives the required $T$.
\end{proof}

\subsection{Analytic convergence of the normal form}\label{analyticconvergence}
Fefferman and Graham \cite[Theorem~3.10, Remark~3.12 and the end of Chapter~3]{FG12} give the formal normal form and explain that analytic convergence follows from the singular initial-value theory of Baouendi and Goulaouic \cite{BG76}. The convergence results of Kichenassamy \cite{Kic04} also cover logarithmic expansions. We give a direct majorant argument for the log-free series with any admissible analytic ambiguity. Write $\mathsf E=\rho\partial_\rho$. The tangential Ricci equation, multiplied by $\rho$, is
\begin{align}
 0={}&\mathsf E(\mathsf E-m)G-\tfrac12\tr(G^{-1}\mathsf EG)G
 -(\mathsf EG)G^{-1}(\mathsf EG)\notag\\
 &+\tfrac12\tr(G^{-1}\mathsf EG)\mathsf EG+\rho\Ric(G).\label{metricrecursion}
\end{align}
The linear coefficient at degree $s$ on a new tensor $h$ is
\[
 L_sh=s(s-m)h-\tfrac{s}{2}\tr(g^{-1}h)g
      =s(s-m)h_0+s(s-n)h_1,
\]
where $h_1=(\tr_g h/n)g$. The $\rho\rho$ equation fixes the trace at $s=n$, with coefficient $-n(n-1)/2$ on $\tr_g g_n$ at degree $n-2$, leaving $m!\operatorname{tf}(g_m)$ as ambiguity. In particular the leading changes in $\widetilde\Ric_{i\rho}$ at degree $m-1$ and $\widetilde\Ric_{\rho\rho}$ at degree $m-2$ are respectively
\[
 \tfrac m2(\nabla^jS_{ij}-\nabla_i\tr_g S),\qquad
 -\tfrac{m(m-1)}2\tr_g S.
\]
No propagation of constraints is inferred from the tangential equation alone.

Choose a complex polydisc on which $g,g^{-1}$ and the finitely many coefficients through $N=2n$ are holomorphic and bounded. Put $d(x)=\min(1,\operatorname{dist}(x,\partial\Omega))$ (using the polydisc coordinate distance), $\|f\|_a=\sup d^a|f|$ in a submultiplicative component norm and $a_s=\|g_s\|_{2s}$. Cauchy's estimate on the coordinate circle of radius $d/(a+2)$ gives
\[
 \|\partial_i f\|_{a+1}\le e(a+2)\|f\|_a,\qquad
 \|\partial_i\partial_j f\|_{a+2}\le e^2(a+2)(a+3)\|f\|_a.
\]
For $s>N$, the inverse of $L_s$ is bounded by $C_0/s^2$ in these norms. Write $u(z)=\sum_{s\ge1}a_sz^s$ formally. If $M$ bounds $g,g^{-1}$, the Neumann expansion of $G^{-1}$ is majorised coefficientwise by $M/(1-Mu)$ and that of $G^{-1}-g^{-1}$ by $M^2u/(1-Mu)$. After subtracting the linear part, each radial term in \eqref{metricrecursion} contains at least two positive-degree factors; the factors of $\mathsf E$ cost at most $s^2$. The spatial Ricci term is a sum of contractions of $G^{-1}\partial^2G$ and $G^{-1}G^{-1}\partial G\,\partial G$. Its coefficient at degree $s-1$ has total weight $2s$ after the two spatial derivatives, with derivative cost at most a constant times $s^2$. Division by $L_s$ cancels both costs. The product estimate therefore gives, for some $C\ge1$,
\[
 a_s\le [z^s]\frac{C(u^2+z)}{(1-Cu)^4},\qquad s>N.
\]
Indeed the radial terms are bounded by a constant times $u^2(1+u)/(1-Mu)$ and the spatial terms by a constant times $z(1+u)^2/(1-Mu)^2$. Enlarging $C$ gives the displayed bound. The right hand side uses only $a_j$ with $j<s$.

Set $p(z)=\sum_{s=1}^Na_sz^s$. The analytic implicit function theorem gives a convergent germ $w(0)=0$ solving
\[
 w=p(z)+\frac{C(w^2+z)}{(1-Cw)^4}.
\]
Its coefficients are non-negative and dominate $a_s$ by induction. On a smaller polydisc $d\ge\delta>0$, so $|g_s|\le a_s\delta^{-2s}$ and the metric series converges jointly for sufficiently small $|\rho|$. Non-degeneracy persists after shrinking. All Ricci components vanish by their full formal identities and analyticity. This proves the convergence assertion of Proposition~\ref{preserve} and applies also at singular points with an admissible analytic ambiguity and to the odd-dimensional integer-power recursion.

\section{Exceptional points and limitations of ambient extension}\label{sec:canonicalexceptional}
\subsection{The lifting problem at singular points}\label{removabilityA}\label{singular}
For a reduction of generic rank zero Theorem~\ref{canonical} reduces extension to removability of the critical correction. For a general proper reduction we return to the two lifting problems of Section~\ref{sec:extension}. Suppose that the Fefferman--Graham obstruction vanishes and let $a$ be defined by an admissible reference metric. A preserving formal ambient metric exists in a neighbourhood of the given point if and only if $a\in\im J$ on germs and $\delta(a)=0$. The first condition is an image condition in the module of sections in the chosen category, not merely an image condition on each fibre. The fibre kernel of $J$ is the trace-free symmetric square of the nilradical intersection, which need not form a vector bundle at a rank jump. If a lift $S_0$ exists, the compatibility identity \eqref{div} makes $\Div S_0$ a germ in $\ker j$; it can be removed precisely when it belongs to $\Div(\ker J)$. The criterion is independent of the admissible reference and of scale. All resulting germs form a torsor for $\ker J\cap\ker\Div$. This characterises formal extension and, by convergence for analytic germs, analytic extension.

There is nevertheless a universal restriction on the ambiguity at exceptional points. By \cite[Proposition~3.7]{H26B}, every continuous intersection section vanishes at a non-regular point of a proper algebra. Every differentiable symmetric section supported on the intersections has zero value and first jet there. Thus if two preserving normal forms for the same proper reduction extend across such a point, their critical coefficient differences have zero value and first jet there. For positive generic rank the rank-jump locus has no hypersurface stratum. These statements follow by model comparison in a radial parallel frame and apply to the prescribed algebra, regardless of whether it is realised as exact holonomy. Existence of the algebraic correction and solvability of the divergence equation at singular points are separate questions. We do not know whether the secondary class can be non-zero for analytic conformal data satisfying the algebraic germ condition; we leave the systematic study of these singular lifting problems aside here.

\subsection{Almost Einstein structures}\label{app:almostEinstein}
A non-zero parallel standard tractor $I$ has stabiliser of generic rank zero: if $(I,X)\ne0$, a wedge $X\wedge w$ killing $I$ must vanish. On the Einstein locus the canonical ambient metric is just the usual Einstein ambient metric. Its continuation across the zero set of the Einstein scale need not exist. For the geometry of this zero set in definite signature see \cite{Gov10}.

For an analytic Poincar\'e--Einstein metric $g_+=r^{-2}(dr^2+h_r)$ of dimension $n=2m$, the normal form in the compactified scale, on $r>0$, is $g_\rho=dr^2+h_{\sqrt{r^2-2\rho}}$. This follows from the Einstein ambient metric $dy^2-ds^2+s^2g_+$ by setting $y=tr$ and $s=t\sqrt{r^2-2\rho}$. The expansion is even below order $n-1$. The contribution of the coefficient $h_{n-1}$ of $r^{n-1}$ to $g_m$ is
\[
 (-2)^m\binom{m-1/2}{m}\frac{h_{n-1}}{r}.
\]
Thus a non-zero first odd coefficient gives a non-removable simple pole. For an even analytic expansion the same normal form extends analytically and preserves the tractor holonomy by Theorem~\ref{canonical}. This recovers the parity condition of \cite[Propositions~4.5--4.6]{GW12}.

For an example in every even dimension $n\ge4$ put $\ell=n-1$ and take
\[
 g_+=z^{-2}\big(f^{-1}dz^2+f\,d\tau^2+\textstyle\sum_{a=1}^{n-2}(dx^a)^2\big),
 \qquad f=1-\mu z^\ell,\quad \mu\ne0 .
\]
The compactified metric $\bar g=z^2g_+$ is analytic across $z=0$. On its two-dimensional factor $\Ric=-\tfrac12 f''\bar g_2$ and $D^2z=\tfrac12 f'\bar g_2$, with both tensors zero on the flat factor. Since $|dz|^2=f$, the conformal change formula and $zf'=\ell(f-1)$, $zf''=(\ell-1)f'$ give $\Ric(g_+)=-\ell g_+$. The geodesic defining function satisfies $dr/r=dz/(z\sqrt f)$ and $r/z\to1$. Hence
\[
 r/z=1+\frac{\mu}{2\ell}z^\ell+O(z^{2\ell}),\qquad
 h_r=h_0+\mu r^\ell\big(\ell^{-1}h_0-d\tau^2\big)+O(r^{2\ell}).
\]
Thus $h_{n-1}\ne0$ and the pole occurs along the entire zero set.

\begin{rema}[Failure at an almost Einstein zero]\label{AEzero}
In dimension four the same example exhibits a pointwise obstruction. Write $s=z$, $a=\mu$ and $f(s)=1-as^3>0$, so that
\[
 g=g_2+dx^2+dy^2,\qquad g_2=f^{-1}ds^2+f\,d\tau^2.
\]
The Gauss curvature of $g_2$ is $3as$. Thus $P=as g_2-\tfrac{as}{2}(dx^2+dy^2)$ and $\nabla^2s+sP=-\tfrac{as^2}{2}g$. The parallel tractor $I=sY+Z(f\partial_s)+\tfrac{as^2}{2}X$ has norm one. The metric $s^{-2}g$ is Einstein away from $s=0$, so the obstruction vanishes. The stabiliser of $I$ has generic rank zero. At $s=0$, however, $I=Z_s$ and $C_{s\tau\tau}=af=a$. Pair symmetry of ambient curvature at the cone gives
\[
 (\widetilde R(Y,Z_\tau)I,Z_\tau)
     =(\widetilde R(Z_s,Z_\tau)Y,Z_\tau)=a.
\]
No ambient curvature completion preserving $I$ is possible there. For $s\ne0$, preservation would give
\[
 (\widetilde R(Y,Z_\tau)Y,Z_\tau)=-af(s)^2/s,
\]
so the canonical critical coefficient has a non-removable simple pole. The obstruction is already pointwise algebraic.
\end{rema}

\subsection{Patterson--Walker structures}
The explicit ambient metric of \cite{HSSTZ18} need not preserve tractor holonomy. In the following examples the possible ambient holonomies depend on whether the centre lies on the zero section.

Let $D$ be an analytic special torsion-free affine connection on a surface and suppose that its Thomas cone has holonomy algebra $\slie(3,\mathbb R)$. Consider the conformal Patterson--Walker extension of its projective structure \cite{PW52,HSSTZ19}. Write $V=U\oplus U^*$ for the tractor space, with $U$ horizontal and $U^*$ vertical. The two summands correspond to parallel maximal isotropic tractor subbundles. Put
\[
 \h=\slie(U),\qquad
 \h_+=\h\ltimes\Lambda^2 U,\qquad
 \h_-=\h\ltimes\Lambda^2 U^*.
\]
The canonical tractor has both components non-zero off the zero section and lies in the horizontal summand on the zero section.

\begin{prop}[Ambient holonomy of a Patterson--Walker surface]\label{PWzero}
The normal tractor holonomy is $\h$. Off the zero section the possible holonomy algebras of analytic Ricci-flat ambient germs are
\[
 \h,\qquad \h_+,\qquad \h_-,\qquad \so(3,3).
\]
At a point on the zero section only $\h_-$ and $\so(3,3)$ occur. The explicit ambient metric of \cite{HSSTZ18} has holonomy $\h_-$ throughout.
\end{prop}
\begin{proof}
Write $\bar D$ for the Thomas cone connection, $E$ for its Euler field and $e_i$ for lifted coordinate fields. In a volume scale one has
\[
 \bar D E=\mathrm{id},\qquad \bar D_E e_i=e_i,\qquad
 \bar D_i e_j=D_i e_j-\Ric^D_{ij}E.
\]
Its curvature is determined by $\bar R(e_1,e_2)e_i=-C_iE$, where $C_i=D_1\Ric^D_{2i}-D_2\Ric^D_{1i}$ are the projective Cotton components. On the cotangent bundle of the Thomas cone the Patterson--Walker metric is the pairing of the horizontal and vertical spaces by evaluation. It is the straight Ricci-flat ambient metric of \cite{HSSTZ18}. Its Euler field at a covector $\xi$ is $E^H+\xi^V$ and its metric cone is given by $\xi(E)=0$.

The vertical connection is the pullback of the dual of $\bar D$. For horizontal lifts the vertical component of the connection is given by contractions of $\xi$ with $\bar R$, by the Koszul formula. It therefore vanishes on the metric cone. The tractor connection is thus the pullback of the direct sum of $\bar D$ and its dual, giving precisely $\h$. The ambient connection preserves the vertical summand and its volume, so its holonomy is contained in $\h_-$.

As an $\h$-module the orthogonal algebra splits as
\[
 \so(V)=\slie(U)\oplus\mathbb R\oplus\Lambda^2 U\oplus\Lambda^2 U^*.
\]
The two exterior squares are inequivalent irreducible modules and their brackets span $\gl(U)$. Thus the only possible containing algebras are $\h$, $\h_+$, $\h_-$, their extensions by the grading line and $\so(V)$. For an isotropic line $\ell$ with non-zero components in both summands, the nilradical intersections of $\gl(U)$ and $\slie(U)$ coincide. For either $L=U$ or $U^*$, the stabiliser of $L$ intersects $\mathfrak p_{\ell,+}$ in $X\wedge(L\cap X^\perp)$, where $X$ spans $\ell$. This has dimension two and consists of endomorphisms of trace zero on $L$. Consequently adjoining the grading line does not enlarge these intersections. The two-dimensional intersections for $\h_\pm$ strictly contain the one-dimensional intersection for $\h$ and generate the respective exterior-square modules modulo $\h$. These are minimum-rank intersections. Theorem~\ref{main} gives the first list, and its necessary condition excludes any further algebra at every point.

On the zero section take $Y$ to be the vertical covector dual to $E$ and annihilating the lifted coordinate fields. In the corresponding cone scale it is the transverse null normal. By pair symmetry and the dual cone connection the explicit metric satisfies
\[
 (\widetilde R(Y,e_i^H)e_1^H,e_2^H)
   =(\widetilde R(e_1^H,e_2^H)Y,e_i^H)=C_i.
\]
In dimension four the critical curvature of Theorem~\ref{reconstruct} is the ambient curvature itself. Changing the ambiguity changes the endomorphism in the first pairing by an element of $\mathfrak p_{[X],+}$. Since $X,e_1^H,e_2^H\in U$, this does not change the pairing. An endomorphism preserving $U$ has zero such pairing. The Cotton components cannot vanish identically on any neighbourhood, since this would make the Thomas cone flat. Hence no ambient germ centred on the zero section preserves the horizontal summand. This excludes $\h$ and $\h_+$. The explicit metric therefore has holonomy $\h_-$ at the zero section and, by analytic continuation on connected local domains of the explicit metric, off it as well. Full orthogonal holonomy is realised at every point by Theorem~\ref{main}.
\end{proof}

For an explicit surface take the special affine connection with Christoffel symbols $\Gamma^2_{11}=y^2$, $\Gamma^1_{22}=x^2$ and all others zero. Its Ricci tensor is
\[
 \Ric^D=\begin{pmatrix}2y&-x^2y^2\\-x^2y^2&2x\end{pmatrix},\qquad
 (C_1,C_2)=(-2-4xy^2,2+4x^2y).
\]
In the Thomas frame $(E,e_1,e_2)$ let $Q$ be the projective tractor curvature component in the coordinate directions and $\mathsf D_i$ the induced derivative on its endomorphism component. At the origin, with indices $0,1,2$ and elementary matrices $E_{ij}$, direct differentiation gives
\[
 \begin{array}{ll}
 Q=2E_{01}-2E_{02},&\mathsf D_1\mathsf D_1Q=-4E_{10},\\
 \mathsf D_2\mathsf D_1Q=2E_{10}-2E_{20},&
 \mathsf D_2\mathsf D_1\mathsf D_1Q=-8E_{01}-4E_{02}.
 \end{array}
\]
These generate $\slie(3,\mathbb R)$ by brackets. Differentiating the arguments of the curvature tensor as well adds only lower-order values, so the analytic holonomy is full.

The pole can also be seen directly. Over a fixed base point take $X=E+\lambda e^1$ in the horizontal and vertical tractor frame of the explicit metric, with $Y$ the vertical covector dual to $E$. The orthogonal complement of $\langle X,Y\rangle$ contains $u_1=e_1-\lambda Y$, $u_2=e_2$ with duals $e^1,e^2$. If the new curvature preserves $U$, pair symmetry gives $R_{\rm new}(e_1,e_2)=0$. By Theorem~\ref{reconstruct} its change $B$ satisfies $B(u_1,u_2)=0$ and $B(Y,u_2)Y=S^\sharp u_2$ for the ordinary critical coefficient change $S$. Since the explicit curvature has $R(e_1,e_2)Y=\sum_i C_i e^i$, we obtain
\[
 S(u_2,u_i)=-C_i/\lambda\qquad(i=1,2).
\]
Thus a preserving ambiguity has a non-removable pole wherever the Cotton tensor is non-zero.

In particular the classical Patterson--Walker ambient metric does not preserve all parallel tractors even off the zero section, although there exist other ambient metrics which do. At the zero section the failure of simultaneous extension already occurs in the algebraic curvature lifting problem wherever the projective Cotton tensor is non-zero. Even at its zeros there is no holonomy-preserving analytic ambient germ centred on the zero section. The obstruction tensor of the conformal structure vanishes identically; the additional obstruction is associated to the exceptional curved orbit of codimension two.

\paragraph{A smooth modification.}
The local tractor holonomy of the preceding example can be enlarged without changing the infinite jet at the origin. This gives a limitation on Theorem~\ref{infequalityA}.

\begin{prop}[Failure of infinitesimal equality at a regular point]\label{PWinfA}
There is a smooth obstruction-flat conformal structure of signature $(2,2)$ with a point $o$ regular for its local tractor holonomy algebra $\h_-$ such that, for every smooth representative of every formal Ricci-flat ambient metric and every $z\in\mathcal G_o$,
\[
 \mathfrak a_o=\slie(U)\subsetneq\h_-=\slie(U)\ltimes\Lambda^2U^*\subseteq\mathfrak b_z .
\]
There is a smooth Ricci-flat ambient metric with $\mathfrak b_z=\h_-$ and holonomy algebra $\h_-$.
\end{prop}
\begin{proof}
For the explicit surface above, with cotangent coordinates $p,q$, put
\[
 g_0=2\,dx\,dp+2\,dy\,dq-2qy^2\,dx^2-2px^2\,dy^2,\qquad
 g=g_0+y^2f(x)\,dx^2,
\]
where $f(0)=0$ and $f(x)=e^{-1/x^2}$ for $x\ne0$. At the origin $o$ put $U=\langle X,Z_x,Z_y\rangle$ and $U^*=\langle Y,Z_p,Z_q\rangle$. Since $g$ and $g_0$ agree to infinite order at $o$, the calculation for $g_0$ above gives $\mathfrak a_o=\slie(U)$.

By \cite[Section~2.2 and Theorem~7.1]{HSSZ23} both metrics have Schouten tensor $P$ given by the pullback of $\Ric^D$, and with $s=t\rho$ the metric
\[
 \widetilde g=2\,dt\,ds+t^2g+2tsP
\]
is Ricci-flat. The distribution $\langle\partial_s,\partial_p,\partial_q\rangle$ is parallel with flat determinant connection. Indeed, writing $p_1=p$, $p_2=q$ and using $i$ for a base direction, one obtains
\[
 \widetilde\nabla_i\partial_s=t^{-1}P_{ij}\partial_{p_j},\qquad
 \widetilde\nabla_i\partial_{p_j}=-\Gamma^j_{ik}\partial_{p_k}-t\delta_{ij}\partial_s,\qquad
 \widetilde\nabla_t\partial_{p_j}=t^{-1}\partial_{p_j}.
\]
The other derivatives of these three fields vanish. Since $\Gamma^j_{ij}=0$, the trace is $2\,dt/t$. Hence the ambient and tractor holonomy algebras are contained in $\h_-$.

Along $\gamma(a)=(a,0,0,0)$ the two metrics agree to first order and have the same Schouten tensor, so the tractor connections agree. For their curvatures $\Omega,\Omega^0$ the only change comes from $\partial_y^2(g-g_0)_{xx}=2f(a)$. Thus
\[
 (\Omega-\Omega^0)_{xy}Z_x=f(a)Z_q,\qquad
 (\Omega-\Omega^0)_{xy}Z_y=-f(a)Z_p,
\]
with zero on the remaining frame vectors. Transport back to $o$ along $\gamma$. The unmodified curvature takes values in $\slie(U)$ after transport, and this algebra already lies in the local tractor holonomy algebra of $g$. By Ambrose--Singer the latter therefore contains the transported difference, a non-zero element of $\Lambda^2U^*$ for $a\ne0$. Irreducibility of this $\slie(U)$-module gives $\h_-$ on every neighbourhood, hence also for the ambient metric above. Since $X_o\notin U^*$, the intersection for $\h_-$ has its minimum dimension two by the calculation in Proposition~\ref{PWzero}.

Finally, for any choice of ambient metric as in the statement, pair symmetry at the cone gives, with $e_1=Z_x$, $e_2=Z_y$,
\[
 (\widetilde R(Y,e_i)e_1,e_2)=(\Omega_{xy}Y,e_i)=C_i,\qquad (C_1,C_2)=(-2,2).
\]
Thus $\mathfrak b_z$ contains an element with non-zero $\Lambda^2 U^*$-component. It contains $\slie(U)$, and the four summands of $\so(V)$ in the proof of Proposition~\ref{PWzero} are pairwise inequivalent irreducible $\slie(U)$-modules. Hence $\h_-\subseteq\mathfrak b_z$, with equality for the explicit metric.
\end{proof}

\subsection{Incidence with a complementary pair}
In the unmodified surface example the canonical line meets one of two complementary maximal isotropic tractor subbundles along the zero section. In higher dimensions such incidence has a different consequence.

\begin{prop}[Incidence and local flatness]\label{incidenceA}
Let a smooth conformal manifold of dimension $n\ge6$ admit parallel complementary maximal isotropic tractor subbundles $\mathcal E,\mathcal F$. If the canonical line at $o$ lies in either summand, the conformal structure is flat in a neighbourhood of $o$. In particular the local tractor holonomy there admits a holonomy-preserving flat ambient extension.
\end{prop}
\begin{proof}
After interchanging the summands suppose $X_o\in\mathcal E_o$. Let $K$ act by $1$ on $\mathcal E$ and by $-1$ on $\mathcal F$. This is a skew parallel involution. Fix a scale and let $H$ be the curvature along its scale section of a straight ambient metric to finite order \cite{FG12}. Then
\[
 H(X,\cdot)=0,\qquad H(Z(u),Z(w))=\Omega(u,w),\qquad [H(A,B),K]=0
\]
for all tractor inputs $A,B$, where $\Omega$ denotes tractor curvature. Indeed, the complementary pair forces $n$ even. By skew symmetry the value of the undifferentiated curvature involves at most one transverse input, within the allowance $n/2-2\ge1$ in \cite[(1-4) and Theorem~1.1]{CGGH16}. Thus each value belongs to infinitesimal tractor holonomy and commutes with $K$. Pair symmetry now gives
\[
 H(KX,\cdot)=0,\qquad H(e^{tK}A,e^{tK}B)=H(A,B).
\]
For the first identity all values annihilate $KX$. For the second, move the exponential to the last two slots and use orthogonality and commutation.

Write $KX=Z(v)+aX$, $q=\operatorname{pr}_{\mathcal F}X$. Then $a(o)=1$, $\iota_v\Omega=0$ and
\[
 \nabla_v q=-(1+a)q,\qquad |v|\le C|q|.
\]
Indeed $\nabla_v X=Z(v)$, and $KX=X-2q$ gives the bound in auxiliary positive norms. Choose a relatively compact chart about $o$ with $a>1/2$. In a smooth frame along an integral curve of $v$ the ordinary derivative of $q$ differs from $-(1+a)q$ by $O(|q|^2)$. Shrinking the chart gives $|q(t)|\le e^{-t}|q(0)|$ up to first exit. Since $q(o)=0$, the resulting length bound $C|q(0)|$ prevents exit for starting points sufficiently close to $o$. Hence the flow $\phi_t$ exists there for all $t\ge0$. Tractor parallel transport $P_t$ along each orbit and its inverse are bounded, by the length bound and boundedness of the connection coefficients.

Put $F_t=P_t e^{tK_x}$ over the orbit of $x$ and $b(t,x)=\exp\int_0^t a(\phi_s x)\,ds$. Then
\[
 F_t X_x=b(t,x)X_{\phi_t x},
\]
since both sides solve $\nabla_t S=KS$ with the same initial value. Moreover $F_t$ intertwines tractor connections. Indeed, along a variation of starting points the covariant derivative in the variation direction commutes with $\nabla_t-K$, by $\iota_v\Omega=0$ and $\nabla K=0$. Uniqueness gives the intertwining identity and hence the corresponding identity for curvature. Differentiating the display in the initial point gives
$F_t Z_x(w)=b(t,x) Z_{\phi_t x}(d\phi_t w)$ modulo $X_{\phi_t x}$. Using the two invariances of $H$ we obtain
\[
 H_{\phi_t x}(P_t Z_x(u),P_t Z_x(w))
 = b(t,x)^2 P_t\Omega_x(u,w)P_t^{-1}.
\]
The left side is bounded and $b(t,x)\ge e^{t/2}$. Boundedness of $P_t^{\pm1}$ implies $\Omega_x=0$ for all $x$ in a neighbourhood of $o$. The flat model gives the claimed ambient metric.
\end{proof}
The conclusion concerns the holonomy of a germ. Proposition~\ref{PWzero} shows why the dimension restriction is essential.

\section{Classification of ambient holonomy enlargements}\label{sec:classificationconsequences}

By Theorem~\ref{ambientclassification} every formal ambient holonomy algebra in our setting is a conformal Berger algebra. The same holds for the holonomy algebra of an analytic Ricci-flat ambient metric. We can therefore apply the algebraic classifications in \cite{H26B} to the ambient algebra itself. For a fixed obstruction-flat conformal structure, Theorem~\ref{main} then determines which containing algebras occur in their given embeddings.

\subsection{Completely reducible ambient holonomy}
\begin{cor}\label{completereducibleA}
Let $(M,c)$ be real-analytic and obstruction-flat of even dimension $n=p+q\ge4$. Suppose $\hprescribed\supsetneq\h$ acts completely reducibly on the real standard tractor space. Then $\hprescribed$ occurs locally as ambient holonomy on a dense open set if and only if, in its given embedding, it is one of
\[
\begin{array}{c|c|c}
 \hprescribed & \text{ambient signature} & \text{generic rank of }\hprescribed^1\\ \hline
 \so(p+1,q+1)&(p+1,q+1)&n\\
 \mathfrak{su}(a,b)&(2a,2b)&1\\
 \mathfrak{spin}(4,3)&(4,4)&3\\
 \slie(k,\mathbb R)&(k,k)&1
\end{array}
\]
where $a,b\ge1$, $a+b\ge3$ and $k=(n+2)/2\ge3$. The spin representation is the real eight-dimensional one; the special linear algebra acts by the standard representation and its dual on complementary maximal isotropic subspaces. The first three entries are regular everywhere, and the last is regular precisely where the canonical tractor line lies in neither summand. Each occurs at every $\hprescribed$-regular point, retaining any prescribed finite jet of an existing metric preserving $\hprescribed$. For the two rank-one entries strict containment already implies obstruction-flatness.
\end{cor}
\begin{proof}
By Theorem~\ref{ambientclassification} a strict enlargement satisfies $\hprescribed=\h+\mathfrak j(\hprescribed)$ with $\mathfrak j(\hprescribed)\ne0$. A proper non-degenerate splitting gives generic rank zero. Indeed, for a generic null vector $X=X_1+X_2$ the vanishing mixed block of $X\wedge w$ forces $w$ to be proportional to $X$. Thus only a single indecomposable block in \cite[Theorem~4.3 and Appendix~A.1]{H26B} can occur. The irreducible cases and their constant ranks follow from \cite[Theorem~D]{H26B}.

In each underlying real representation of a complex metric module, complex-skew endomorphisms have real rank divisible by four. Thus no non-zero element can belong to $\mathfrak p_{\ell,+}$. In the doubled real symplectic representation on $W\otimes\mathbb R^2$ a rank-two element has image $L\otimes\mathbb R^2$ for a line $L\subset W$. A generic null vector has independent components in $W$ and hence cannot lie in such an image. This leaves the split dual pair. For $X=z+y\in E\oplus E^*$ with both components non-zero its intersection is the line spanned by $y\wedge z$ as in Section~\ref{larger}. For $0\ne X\in E$ it is $X\wedge\operatorname{ann}_{E^*}(X)$, of dimension $k-1$, and similarly for $X\in E^*$.

Each listed algebra is its own nilradical-generated ideal by \cite[Theorem~6.1]{H26B}. The converse and finite-jet assertion follow from Theorem~\ref{main}, and automatic obstruction-flatness in rank one from Corollary~\ref{rankoneobstructionA}.
\end{proof}
No complete reducibility of $\h$ is required. In particular, the quaternionic and complex orthogonal holonomies that occur as conformal holonomies (\cite[Theorem~D]{H26B}) cannot occur as strict ambient holonomy enlargements. In definite signature the first entry is the only possible strict enlargement, as discussed in Section~\ref{sec:rigidity}.

\subsection{Lorentzian ambient holonomy}
\begin{cor}\label{lorentzianA}
Let $(M,c)$ be real-analytic of Lorentzian signature $(n-1,1)$, $n=2m\ge4$. The only strict ambient holonomy enlargements are
\[
 \so(n,2),\qquad \mathfrak{su}(m,1),\qquad \h+\mathfrak j_U,
\]
where each indicated algebra strictly contains $\h$ and in the last case $U$ is an $\h$-invariant totally isotropic tractor two-plane with
\[
 \mathfrak j_U=\slie(U)\ltimes\mathfrak p_{U,+},\qquad
 \mathfrak p_{U,+}\cong(U\otimes(U^\perp/U))\oplus\Lambda^2U
\]
in a Witt splitting. Conversely each such strict algebra occurs at every regular point of the prescribed reduction if the obstruction vanishes. For the two proper enlargements the obstruction vanishes automatically and $\h^1$ is generically trivial. The first two algebras are regular everywhere, and the last is regular precisely where $X\notin U$.
\end{cor}
\begin{proof}
The irreducible cases follow from Corollary~\ref{completereducibleA}. In the reducible case strictness implies $\mathfrak j(\hprescribed)\ne0$. By \cite[Theorem~F and Proposition~B.3]{H26B} the algebra $\hprescribed$ preserves a totally isotropic two-plane $U$ and has $\mathfrak j(\hprescribed)=\mathfrak j_U$. The necessity in Theorem~\ref{main} gives $\hprescribed=\h+\mathfrak j_U$. In the last case $\mathfrak j(\h+\mathfrak j_U)=\mathfrak j_U$ by \cite[Lemma~2.10]{H26B}. For $X\notin U$, definiteness of $U^\perp/U$ gives $(X,U)\ne0$, so the intersection is a line. For $X\in U$ every $X\wedge w$ with $w\perp X$ belongs to $\mathfrak j_U$. The other two entries equal their own nilradical-generated ideals. Thus Theorem~\ref{main} gives the converse. The proper enlargements have rank one generically, so Corollary~\ref{rankoneobstructionA} gives automatic obstruction-flatness and generic rank zero of the source.
\end{proof}

For smooth Lorentzian conformal structures the same proof gives the corresponding classification of formal ambient holonomy algebras.

\begin{cor}\label{flatlorentzianA}
Over the flat Lorentzian conformal model of even dimension $n=2m\ge4$ there are precisely four local analytic ambient holonomy types up to orthogonal conjugacy:
\begin{center}
\begin{tikzpicture}[x=1cm,y=1cm,every node/.style={font=\small},
 incl/.style={-{Stealth[length=2mm]},semithick}]
 \node (g) at (0,1.2) {$\so(n,2)$};
 \node (u) at (-2,0) {$\mathfrak{su}(m,1)$};
 \node (p) at (2,0) {$\mathfrak j_U$};
 \node (z) at (0,-1.2) {$0$};
 \draw[incl] (z) -- (u); \draw[incl] (z) -- (p);
 \draw[incl] (u) -- (g); \draw[incl] (p) -- (g);
\end{tikzpicture}
\end{center}
All four occur with any prescribed finite jet of the flat ambient metric at a regular point of the corresponding reduction.
\end{cor}
\begin{proof}
The classification over the flat model follows from Corollary~\ref{lorentzianA} with $\h=0$. The two proper non-trivial types are incomparable. The special unitary algebra acts irreducibly, whereas $\mathfrak j_U$ preserves $U$. Conversely, an orthogonal complex structure commuting with $\mathfrak j_U$ would preserve $U$, the image of $\Lambda^2U$, and its restriction would commute with $\slie(U)$, which is impossible. The plane $U$ may be chosen so that a given cone point is regular. For fixed $U$ the realisation is on the locus $X\notin U$.
\end{proof}
Remark~\ref{flatexample} gives an explicit metric with holonomy $\mathfrak j_U$. The corresponding geometric reduction is discussed under conformal pure radiation in Section~\ref{sec:geometricapplications}.

\subsection{Irreducible inclusions}\label{app:irreducible}

\begin{cor}\label{inclusionsA}
Let $(M,c)$ be real-analytic and obstruction-flat of even dimension $n\ge4$ with irreducible conformal holonomy algebra $\h$. Apart from enlargement to the full orthogonal algebra, the only strict ambient holonomy enlargements, up to orthogonal equivalence, are
\[
 \mathfrak{sp}(r,s)\subset\mathfrak{su}(2r,2s),\qquad
 \mathfrak{sp}(1,1)\subset\mathfrak{spin}(4,3),\qquad
 \mathfrak{su}(2,2)\subset\mathfrak{spin}(4,3),
 \quad r,s\ge1 .
\]
Every such containing algebra occurs locally at every point, retaining any prescribed finite jet there of an analytic ambient metric preserving the containing algebra.
\end{cor}
\begin{proof}
Every containing algebra acts irreducibly. By Corollary~\ref{completereducibleA} the only proper targets are special unitary and split spin. For a special unitary target the source must commute with an orthogonal complex structure. In the irreducible list of \cite[Theorem~D]{H26B} the underlying real modules of the complex algebras have commutant $\C$ with self-adjoint complex structure. The split spin module has real commutant, and a special unitary source already has the dimension of the target. This leaves precisely the quaternionic representations. The unit imaginary quaternions give all commuting orthogonal complex structures and the quaternionic action has complex trace zero. Opposite choices give the same algebra, so the containing unitary algebras of a fixed source are parametrised by the lines in $\operatorname{Im}\mathbb H$.

For a split spin target the ambient signature is $(4,4)$. The same list leaves only $\mathfrak{sp}(1,1)$ and $\mathfrak{su}(2,2)$ as strict irreducible sources. To determine the embeddings, consider the two real half-spin modules of $\so(4,4)$. The action on either identifies $\so(4,4)$ with the full orthogonal algebra of the module, by simplicity and dimension. Under triality a split spin subalgebra in its eight-dimensional spin representation is the stabiliser of a non-null spinor in one of these modules.

For the standard quaternionic action choose a commuting orthogonal complex structure. The complexified vector module splits into a four-dimensional complex symplectic space $S$ and its dual. In the exterior algebra model the complexified half-spin modules restrict to $\Lambda^{\rm even}S^*$ and $\Lambda^{\rm odd}S^*$. The invariant spinors are spanned over $\C$ by $1,\omega,\omega^2$, with $\omega$ the symplectic form, and all have the same chirality. Their real space $W$ is non-degenerate by complete reducibility. The centralising $\mathrm{Sp}(1)$ acts on $W$ by rotations. Indeed its circle of complex scalars has weights $-2,0,2$ on the three invariant forms, the exterior degrees shifted by $-2$ in the spin representation. The action is therefore the irreducible real three-dimensional representation. In particular $W$ is definite.

The special unitary algebra for the chosen complex structure fixes the real two-plane corresponding to the span of $1,\omega^2$. The pointwise stabilisers of this plane and of $W$ have dimensions $15$ and $10$, respectively, so they are exactly $\mathfrak{su}(2,2)$ and $\mathfrak{sp}(1,1)$. The pointwise stabiliser of any line in $W$ is $\mathfrak{spin}(4,3)$. Every special unitary source here contains a standard quaternionic subalgebra. Thus the fixed spinors account for all containing split spin algebras, and the rotations of $W$ act transitively on the flags $L\subset W_2\subset W$ of dimensions one and two. Corollary~\ref{completereducibleA} gives the realisations with the stated jet freedom.
\end{proof}

Every irreducible conformal holonomy representation in \cite[Theorem~D]{H26B} occurs locally as the holonomy representation of a Ricci-flat metric cone. In odd dimension this follows from analytic ambient existence and reconstruction (for explicit ambient metrics with split $G_2$ holonomy see \cite{LN12a}). In even dimension apply Theorem~\ref{canonical} in rank zero and Theorem~\ref{ambientclassification} over the flat model in positive rank. Continuation of a given metric cone through a null hypersurface is a separate question.

\linespread{1}\selectfont

\end{document}